\documentclass[11pt]{article}

\usepackage{amsmath}
\usepackage{appendix}
\usepackage{amsthm}
\usepackage[margin=1in]{geometry}
\usepackage{bbm}
\usepackage{amssymb}
\usepackage{setspace}
\usepackage{color}
\usepackage{dsfont}
\usepackage{enumerate}
\usepackage{hyperref}
\usepackage{graphicx}
\usepackage{algorithm,algorithmic}
\usepackage{tikz}
\usepackage[capitalize]{cleveref}

\newtheorem{theorem}{Theorem}[section]
\newtheorem{proposition}[theorem]{Proposition}
\newtheorem{lemma}[theorem]{Lemma}

\theoremstyle{definition}
\newtheorem{definition}{Definition}[section]
\newtheorem{remark}[theorem]{Remark}

\numberwithin{equation}{section}
\usepackage{setspace}

\def\C{\mathbb{C}}

\def\R{\mathbb{R}}

\def\T{\mathbb{T}}
\def\Z{\mathbb{Z}}

\renewcommand{\subset}{\subseteq}
\renewcommand{\hat}{\widehat}
\renewcommand{\tilde}{\widetilde}
\renewcommand{\epsilon}{\varepsilon}

\def\supp{{\rm supp}}
\def\SRF{{\rm SRF}}
\def\md{{\rm md}}
\def\dist{{\rm dist}}

\newcommand{\range}{{\rm range}}

\newcommand{\commentout}[1]{}
\newcommand{\bbone}{\mathbbm{1}}

\newcommand{\calB}{\mathcal{B}}
\newcommand{\calC}{\mathcal{C}}
\newcommand{\calD}{\mathcal{D}}

\newcommand{\calE}{\mathcal{E}}
\newcommand{\calF}{\mathcal{F}}

\newcommand{\calH}{\mathcal{H}}

\newcommand{\calR}{\mathcal{R}}

\newcommand{\calT}{\mathcal{T}}

\newcommand{\diag}{{\rm diag}}
\newcommand{\AB}{{\rm AB}}

\def\andspace{\quad\text{and}\quad}

\title{ESPRIT is optimal for super-resolution}
\author{Albert Fannjiang\thanks{University of California, Davis. Email: cafannjiang@ucdavis.edu} \and Weilin Li\thanks{City University of New York, City College and Graduate Center. Email: wli6@ccny.cuny.edu}}
	
\date{\today}

\begin{document}

\maketitle

\begin{abstract}
	The problem of extracting the continuous ``off-grid" frequencies of a $s$-sparse signal is a fundamental problem in signal processing. Given noisy samples in a temporal band of width $m$, the standard resolution is $1/m$. In the challenging super-resolution regime, where the minimum separation $\Delta$ between the signal frequencies is smaller than $1/m$, the stability of this problem becomes increasingly ill-conditioned as $m\Delta$ decreases. Proving that an efficient algorithm is optimal in the number of samples, resolution, and noise level has been a longstanding open problem. Suppose the spectrum consists of separated clumps each of cardinality at most $\lambda$, there is a $\delta>0$ such that $\Delta\geq \delta$, each amplitude is at least $a_0>0$, and $\eta$ is deterministic additive noise measured in the $\ell^p$ norm for any $p\in [2,\infty]$. We prove that if $m\geq 6s$ and $\|\eta\|_p\leq C_1 a_0 s^{-2} m^{1/p} (cm\delta)^{2\lambda-2}$ , then ESPRIT recovers the true signal frequencies with error at most $C_2 a_0^{-1} \lambda s^3  m^{-1-1/p} (cm\delta)^{-2\lambda+2} \|\eta\|_p$, where $C_1,C_2$ and $c\in (0,1)$ are absolute constants. We provide a minimax lower bound for the frequency error which has the same dependence on $m$, $\delta$, and $\|\eta\|_p$. As a consequence of our results, ESPRIT is the first super-resolution algorithm that is provably optimal with respect to the three most important considerations of this problem.
\end{abstract}


{\bf Math Subject Classification:} 42A05; 42A10; 90C26; 94A12

\section{Introduction} 
The spectral estimation problem is to accurately estimate the frequencies $\Omega:=\{\omega_j\}_{j=1}^s$ and amplitudes $a:=\{a_j\}_{j=1}^s\subset \C\setminus \{0\}$ of a noisy signal,
\begin{equation}\label{eq:model}
	\tilde y:=y+\eta,
	\qquad y_k:=\sum_{j=1}^s a_j e^{2\pi i k\omega_j},
	\qquad k=0,\ldots,2m. 
\end{equation}
This is equivalent to recovering a discrete measure $\mu=\sum_{j=1}^s a_j \delta_{\omega_j}$. For convenience, we let $\calF_m$ be the linear operator such that $\calF_m(\mu)=y$. In this situation, $\eta$ represents some additive perturbation and $2m+1$ is the number of samples with $m$ being the (temporal) bandwidth. While $a$ and $\eta$ are unknown, we will assume $s$ is known for simplicity and ignore estimation of the amplitudes, usually done via least squares after $\Omega$ has been estimated.  

Spectral estimation is a fundamental signal processing task. It is important to note that $\omega_j\in \T:=\R/\Z$ is a continuous ``off-grid" parameter in many of these applications, and therefore, discretization is usually unsuitable \cite{fannjiang2012coherence,duarte2013spectral}. It has been extensively studied in the context of communications, radar, and inverse scattering of point sources, see \cite{krim1996two,kirsch2002music,fannjiang2010compressive}. There is renewed interest in spectral estimation because of new connections to adaptive rational function approximation \cite{wilber2022data,derevianko2023esprit}, and new applications such as quantum computing \cite{helsen2022general,ding2024quantum} and  super-resolution fluorescence microscopy \cite{agarwal2016multiple,chi2020harnessing}, which won the 2014 Nobel Prize in Chemistry.

It is now well-known that the stability of spectral estimation behaves considerably differently in the two complementary regimes. To explain this, let $|\cdot|$ be the (periodic) distance on $\T$ and  
$
\Delta:=\Delta(\Omega)
=\min_{j\ne k} |\omega_j-\omega_k|.
$
By accuracy or error between $\Omega$ and a tuple $\tilde\Omega:=\{\tilde\omega_j\}_{j=1}^s$ (note that $\tilde\Omega$ does not necessarily have to have $s$ distinct elements), we let $\md(\Omega,\tilde\Omega)$ be their matching distance, formally defined as
$$
\md(\Omega,\tilde\Omega)
:=\min_{\text{permutation }\sigma} \max_j |\omega_j- \tilde \omega_{\sigma(j)}|.  
$$

In the {\it well-separated case} where $\Delta\gg 1/m$, spectral estimation is highly stable. For deterministic $\eta$, classical MUSIC, Gradient-MUSIC, and Root-MUSIC are optimal  \cite{fannjiang2026optimality,huber2026sharp} and $\Omega$ can be estimated with error $C\|\eta\|_p/(a_0 m^{1+1/p})$ for an absolute constant $C$ and any $p\in [1,\infty]$. For white noise $\eta$ with variance $\sigma^2$, both ESPRIT \cite{ding2024esprit} and the three aforementioned MUSIC algorithms \cite{fannjiang2026optimality} achieve the optimal rate $C\sigma/m^{3/2}$, disregarding factors polynomial in $\log(m)$. The difference between the stochastic and deterministic cases results from a low-rank property hidden in the spectral estimation problem.

In the {\it super-resolution regime} (or diffraction-limited setting) where $\Delta \ll 1/m$, the problem is more challenging to study and more sensitive to perturbations. The question of finding the best possible algorithm was perhaps first posed by Donoho in \cite{donoho1992superresolution}. Suppose $\calC$ is a class of measures and $\varphi$ is an algorithm which maps a noisy observation $\calF_m(\mu)+\eta$ to an estimate of $\Omega$. If $\eta$ is measured in the $\ell^p$ norm for $p\in [1,\infty]$, the worst case error for $\varphi$ is 
\begin{align*}
	\calE_p(\varphi,\epsilon,\calC)  &=\sup_{\mu\in\calC}\ \sup_{\|\eta\|_p\le\varepsilon}  \md\bigl(\varphi(\calF_m(\mu)+\eta),\supp(\mu)\bigr).
\end{align*}
By taking the infimum over all possible functions $\varphi$, which do not have to be computable, the minimax error is
\begin{align*}
	\calR_p(\epsilon,\calC)&=\inf_\varphi \ \calE_p(\varphi,\epsilon,\calC).
\end{align*}

Before we continue, we clarify our notation for inequalities. We write $x\lesssim y$ if there is an absolute constant $C>0$ such that $x\leq Cy$. We write $x\lesssim_{a,b} y$ if the implicit constant also depends on $a$ and $b$. We write $x\asymp y$ if $x\lesssim y$ and $y\lesssim x$. The symbol $\asymp_{a,b}$ is defined analogously. 

In recent years, significant interest in the super-resolution regime centers around the scenario where $\Omega$ has additional structure. Although \cite{donoho1992superresolution} does not identify the exact minimax rate for such a class, it emphasized the importance of the {\it super-resolution factor}, $\SRF:=1/(m\Delta)\geq 1$, and inequalities of the form error $\leq $ condition number $\times$ noise level, which had a profound impact on this subject. Batenkov, Goldman, and Yomdin \cite{batenkov2021super} established minimax rates for continuously sampled Fourier data for a class $\calC$ of measures whose support $\Omega$ contains one cluster of size $\lambda$, the remaining elements of $\Omega$ are singleton clumps, and $\Delta\geq \delta$. Under additional technical assumptions, they proved that
\begin{align}
	\label{eq:minimax}
	\calR_\infty(\epsilon,\calC)	\asymp_{s,\lambda,a} 
	\frac 1 m (m\delta)^{-2\lambda+2} \epsilon, \qquad \hbox{for}\,\, \epsilon \lesssim_{s,\lambda, a} (m\delta)^{2\lambda-1}.
\end{align}
The appearance of $(m\delta)^{-2\lambda+2}$ should be compared to the well-separated case where it does not appear. 

The minimax rate in \cite{batenkov2021super} was an important breakthrough as it decoupled the problems of estimating the frequencies $\Omega$ versus amplitudes $a$. In particular, their result showed that $\Omega$, which is usually much more important, can be estimated far more accurately than $a$. This was not apparent in prior minimax error analyses \cite{donoho1992superresolution,demanet2015recoverability,li2021stable}, which considered $\Omega$ lying on a thin grid, so a method either estimates them correctly or not, unlike in the continuous ``off-grid" setting. 

A candidate optimal super-resolution algorithm is the celebrated ESPRIT (Estimation of Signal Parameters via Rotational Invariance Techniques) algorithm \cite{kailath1989esprit}. It is known for its computational efficiency, elegance, and natural connection to time-frequency analysis. In our prior work \cite{li2020super}, we showed that under a clumps model and other technical assumptions, ESPRIT estimates the frequencies $\Omega$ with error $\lesssim_{s,\lambda,a} (m \delta)^{-2\lambda+2}\|\eta\|_\infty$, which is sub-optimal by a factor of $m$. 

The study of super-resolution is closely connected to the behavior of the smallest singular value of Fourier matrices. Define the Fourier matrix $\Phi:=\Phi_{m+1}(\Omega)$ with entries $\Phi_{k,j}=e^{2\pi ik\omega_j}$ for $j=1,\dots,s$ and $k=0,\dots,m$. Notice that $y=\calF_m(\mu)=\Phi_{2m+1} a$. It was discovered independently in \cite{batenkov2020conditioning,li2021stable} that if $\Omega$ consists of separated clumps and some other technical conditions hold, then 
\begin{equation}
	\label{eq:fouriersig}
	\sqrt m \, (m\Delta)^{\lambda-1}
	\lesssim_{\lambda,s} \sigma_s(\Phi)
	\lesssim \sqrt{\lambda m}.
\end{equation}
The bounds are sharp in $m$ and $\Delta$. The lower bound communicates a hidden localization phenomenon of the Fourier transform and has motivated substantial follow-up work, see \cite{kunis2020smallest,batenkov2021spectral,barnett2022exponentially,batenkov2023super,li2025multiscale,li2025new,shah2026exponential} and references therein. We will use a result in \cite{li2025multiscale}, stated as \cref{thm:clumps}, which establishes \eqref{eq:fouriersig} under clean and mild assumptions. Our prior result for ESPRIT \cite{li2020super} comes from controlling $\md(\Omega,\tilde\Omega)$ in terms of $\sigma_s(\Phi)$. Since the lower bound in \eqref{eq:fouriersig} is sharp, the missing $1/m$ factor from our prior analysis cannot be attained by sharper estimates for Fourier matrices.

\section{Main results}
Like previous papers, we also consider when $\Omega$ consists of {\it separated clumps}, which roughly means that $\Omega$ can be written as a union of disjoint clumps, each one having diameter $\leq C/m$ and separated from the other clumps by $\geq C/m$.  \cref{def:clumps} formalizes this class. Our results can be applied to more general settings of low density sets, as described in \cref{def:lowdensity}. 

Suppose $\Omega$ consists of separated
clumps in \cref{def:clumps} with $2\le\lambda\le s$, $m\ge 6s$, $0<\delta\leq \Delta(\Omega)$ and $\min_j |a_j|\ge a_0>0$. \cref{thm:ESPRITclumps} proves that for an absolute $c\in (0,1)$, if
\begin{equation}\label{eq:clump-noise2}
	\epsilon_p
	:=\frac{\|\eta\|_p}{a_0 m^{1/p}}
	\lesssim \frac 1 {s^2} (c m\delta)^{2\lambda-2},
\end{equation}
for some $p\in [2,\infty]$, then ESPRIT outputs $\tilde\Omega$ which satisfies
\begin{equation}\label{eq:optimal}
	\md(\Omega,\tilde\Omega)
	\lesssim \lambda s^3\,\frac{1}{m} (cm\delta)^{-2\lambda+2} \epsilon_p.
\end{equation}
It is convenient to think of $\epsilon_p$ as the normalized noise, which is a dimensionless quantity.
\cref{thm:separated} provides an analogous result for the well-separated case. 

Importantly, the dependence on $s$ in inequalities \eqref{eq:clump-noise2}-\eqref{eq:optimal} is  polynomial while the dependence on  $\lambda$ is exponential, indicating  that the clumps are the source of  instability of ESPRIT.  In contrast, any analysis that is purely based on sparsity and disregards geometric properties of $\Omega$ must have a $(cm\delta)^{-2s+2}$ term instead of $(cm\delta)^{-2\lambda+2}$, see the minimax lower bounds in \cite{demanet2015recoverability,li2021stable}. Furthermore, since $m$ represents the bandwidth, this is a large parameter, so the additional $1/m$ factor we obtain in this paper is significant.

To certify optimality of ESPRIT, \cref{thm:minimax} establishes a new minimax lower bound for the class $\calC$ of separated clumps of \cref{def:clumps}. For $m\ge 6s$, the minimax error lower bound and the worst-case error of ESPRIT have the same asymptotic scaling in $m$, $\delta$, and $\|\eta\|_p$. This allows us to assert that ESPRIT is optimal in these parameters, and for $p\in [2,\infty]$ and $\epsilon_p$ defined in \eqref{eq:clump-noise2},
\[
\calR_p(\epsilon,\calC) \asymp_{s,\lambda} \frac{1}{m}\,(m\delta)^{-2\lambda+2} \epsilon_p,\qquad\hbox{for}\,\,
\epsilon_p \lesssim_{s,\lambda} (m\delta)^{2\lambda-1}. 
\]
Additionally, our minimax lower bound shows that the condition $\epsilon_p\lesssim_{s,\lambda} (m\delta)^{2\lambda-1}$ is necessary for the recovery of $\Omega$ with error smaller than $\delta/8$, uniformly over the class of separated clumps. This implies that our upper bound is applicable in any situation where recovery is possible. A more detailed comparison between \cref{thm:minimax} and the prior minimax lower bound in \cite{batenkov2021super} is given in Remark \ref{sec:comparison}, especially in relation to the sample complexity requirement that $m\ge 6s$. 

We can therefore say that ESPRIT is optimal in the bandwidth, resolution, and noise level, which are the three most important parameters in this problem. The sampling complexity of $m\geq 6s$ is optimal up to a constant because there are $2s$ unknown parameters and $2m+1$ samples. This paper finally settles the question of the existence of an optimal super-resolution algorithm, initiated by Donoho in \cite{donoho1992superresolution}.

The minimax optimal estimate \eqref{eq:optimal} is obtained by a symbiotic relationship between the algebraic and analytic components of the ESPRIT algorithm.
\begin{enumerate}
    \item 
    The main analytic tool is an improved \emph{nonharmonic uncertainty principle} in \cref{thm:improved-nonharmonic}, which implies that the row norms of certain structured matrices are about $\sqrt m$ smaller than the worst case upper bound for their full matrix norm. \cref{thm:improved-nonharmonic} is proved by employing a powerful result from polynomial approximation theory \cite{andrievskii2010polynomials}.
    \item 
    We employ several algebraic tools. First, a choice of basis removes perturbations arising solely from change of coordinates. This leads to a manageable formula for a Sylvester type operator. A discrete summation-by-parts formula and low-rank commutator identities reveal cancellations between a Hankel matrix and the translation-modulation duality of Fourier matrices. 
\end{enumerate}

\subsection{Related work}

Our arguments are delicate and they are not covered by previous analyses of ESPRIT \cite{li2020super,ding2024esprit,huang2026stability}. The main difference is that \cite{li2020super,huang2026stability} do not obtain the optimal rate in $m$, whereas \cite{ding2024esprit} obtains the optimal rate for the well-separated case and when the entries of $\eta$ are i.i.d. sub-gaussian random variables. Showing that ESPRIT is optimal for the super-resolution regime for deterministic noise and in all important parameters requires the development of substantially new ideas. The framework developed in this paper can also deal with stochastic noise, which we do not include. 

Both our upper and lower bounds only require $m$ to be linear in $s$. This is significantly different from compressed sensing theory which requires $m \gtrsim \epsilon^{-2} s (\log(m/s))^\alpha$, where $\alpha\geq 1$ and $\epsilon$ is the restricted isometry constant, see \cite{candes2006near,candes2006stable,donoho2006compressed,foucart2013invitation}. Furthermore, it is known that compressed sensing algorithms generally cannot be applied to the super-resolution regime because the Fourier matrix bound in \eqref{eq:fouriersig} implies that the usual restricted isometry property cannot be fulfilled.  

Continuous versions of sparse recovery algorithms were proposed and studied in \cite{candes2014towards,duval2015exact,de2012exact}. Even without noise, if $a$ has both negative and positive entries, then these algorithms may fail in the super-resolution regime. For positive measures, the separation condition can be relaxed and \cite{denoyelle2017support} shows that when $\Omega$ is a single clump of cardinality $s$, a convex optimization algorithm can recover $\Omega$ with error $C_{m,a} \Delta^{-2s+2}\|\eta\|_2$. This should be compared to the minimax rate of $C_s (m\Delta)^{-2s+2} \|\eta\|_2/m^{3/2}$, implied by \cref{thm:minimax} when specialized to a single clump.  

\subsection{Organization}
\Cref{sec:basis} constructs tangent coordinates for the empirical subspace. \Cref{sec:superresolution} bounds the resulting shift perturbation in matrix form. \Cref{sec:optimalratenoise} derives the clump bounds, proves the discrete minimax theorem, and gives a separate stability estimate for well-separated frequencies.

\subsection{Notation}
We write $x\lesssim y$ if there is an absolute constant $C>0$ such that $x\leq Cy$. We write $x\lesssim_{a,b} y$ if the implicit constant also depends on $a$ and $b$. We write $x\asymp y$ if $x\lesssim y$ and $y\lesssim x$. The symbol $\asymp_{a,b}$ is defined analogously. We write $C,C_1,c,c_1$ etc. for an absolute constant whose value may change from line to line. Likewise, $C_{a,b}, c_{a,b}$ are constants that may depend on $a,b$ whose values may change from one line to another. 

For a $z \in \C$, let $\overline z$ be its complex conjugate and $\arg(z)\in [-\pi,\pi)$ be its phase. For a matrix $X$, we let $X^\top$, $X^*$, $\overline X$, and $X^\dagger$ be its transpose, conjugate transpose, complex conjugate, and pseudo-inverse respectively. Let $I_m$ denote the $m\times m$ identity matrix and $\bbone_m\in \C^{m}$ be the vector of all ones. Let $\diag(u_1,\dots,u_m)$ be the $m\times m$ diagonal matrix with entries $u_1,\dots,u_m$. Depending on context, we index entries of a matrix starting with the index `0' or `1'. Let $e_k$ be the $k$-th canonical basis vector, where it may be the case that $k=0$ is allowed. 

We say a complex polynomial $P$ has {\it degree at most $m$} if for some $a_0,\dots,a_m\in \C$, we have $P(z)=\sum_{k=0}^m a_k z^k$ for all $z\in \C$. We say $P$ is {\it monic} and has degree $m$ if $a_m=1$. The restriction of $P$ to the unit circle by $P(e^{2\pi it})$ is an {\it analytic trigonometric polynomial}.

\section{Review of ESPRIT and special matrices}
\label{sec:esprit-review}

The original ESPRIT algorithm was developed in \cite{kailath1989esprit} for a different version of model equation \eqref{eq:model} that involves many realizations or snapshots of $\tilde y$. In the classical version, these snapshots are put into a covariance matrix and analyzed. We use a modified ESPRIT algorithm adapted to model \eqref{eq:model}, discussed in \cite[Section II]{li2020super}. Since we are only given one realization of $\tilde y$, a covariance matrix is not suitable and we use a Hankel matrix. The use of Hankel matrices in this subject dates back to \cite{prony1795essai} and also appeared in the matrix pencil method \cite{hua1990matrixpencil} which is closely related to ESPRIT. 

For a $u\in \C^{2m+1}$, define the Hankel matrix generated from $u$ as
$$
\calH(u) := 
\begin{bmatrix}
	u_0 &\cdots &u_m \\
	\vdots & &\vdots \\
	u_m &\cdots &u_{2m}
\end{bmatrix}\in \C^{(m+1)\times (m+1)}. 
$$
We define the Fourier matrix with $m+1$ rows associated with $\Omega$ by
\[
\Phi
:=\Phi_{m+1}(\Omega)
:=\big[e^{2\pi i k\omega_j}\big]_{k=0,\ldots,m;\,j=1,\ldots,s}.
\]
We define the row-selection matrices
\begin{equation*}
	S_0:=\begin{bmatrix}I_m&0\end{bmatrix},
	\qquad
	S_1:=\begin{bmatrix}0&I_m\end{bmatrix}.
\end{equation*}
We also define the modulation matrix, 
$$
\Lambda
:=\diag\big(e^{2\pi i\omega_1},\ldots,e^{2\pi i\omega_s}\big).
$$
The Fourier matrix $\Phi$ importantly satisfies the shift relation
\begin{equation}\label{eq:espritfund}
	S_1\Phi=S_0\Phi\Lambda.
\end{equation}
This is just the fundamental translation-modulation property of the Fourier transform in disguise: $S_1\Phi$ is a translation of $\Phi$ in ``time", whereas $\Lambda$ is multiplication in ``frequency". 

\begin{algorithm}[t]
	\caption{ESPRIT}
	\label{alg:esprit-review}
	\begin{algorithmic}[1]
		\REQUIRE Samples $\tilde y\in\C^{2m+1}$ and sparsity $s\leq m$.
		\ENSURE Estimated frequencies $\tilde\Omega\subset\T$.
		\STATE Form $\calH(\tilde y)
		=(\tilde y_{j+k})_{j,k=0}^m$.
		\STATE Compute the leading $s$ left singular vectors of $\calH(\tilde y)$
		and collect them in $\tilde U\in\C^{(m+1)\times s}$.
		\STATE Compute the eigenvalues $\tilde\lambda_1,\ldots,\tilde\lambda_s$
		of $(S_0\tilde U)^\dagger S_1\tilde U$.
		\STATE Set $\displaystyle
		\tilde\omega_j=\arg\big(\tilde\lambda_j\big)/(2\pi)\pmod 1$,
		for $j=1,\ldots,s$.
		\RETURN $\tilde\Omega=\{\tilde\omega_j\}_{j=1}^s$.
	\end{algorithmic} \label{alg:esprit}
\end{algorithm}

Let us summarize the noiseless case $\eta=0$ first. In this case, the Hankel matrix admits the factorization,
\begin{equation}
	\calH(y)
	=\Phi A \Phi^\top \qquad A:=\diag(a)
\end{equation}
Since $a_j\not=0$ for each $j$, this implies $\calH(y)$ has rank $s$. Throughout, we let
$$
a_{\min}:=\min_j |a_j|.
$$
If $U$ denotes the leading $s$ left singular vectors of $\calH(y)$, then its columns form an orthonormal basis for the range of $\Phi$. 

Using the shift identity \eqref{eq:espritfund} and that $U=\Phi R$ for some invertible $R$, we have
$$
(S_0 U)^\dagger (S_1U)
= R^{-1} (S_0 \Phi)^\dagger (S_1 \Phi)R
= R^{-1}\Lambda R.
$$
This calculation also shows that the eigenvalues of $(S_0 U)^\dagger (S_1U)$ is invariant under the transformation $U\mapsto UR$. Thus, ESPRIT recovers the parameters $\{\omega_j\}_{j=1}^s$ exactly when there is no noise.  

Given noisy data $\tilde y=y+\eta$ and the sparsity $s$, we let the columns of $\tilde U$ be the leading $s$ left singular vectors of $\calH(\tilde y)$. Assume for now that $S_0\tilde U$ has full column rank and that the estimated eigenvalues $(\tilde\lambda_j)_{j=1}^s$ are nonzero (it is fine if an eigenvalue has multiplicity greater than one); we will provide sufficient conditions on $\eta$ such that this holds. The rationale behind ESPRIT is that if the noise is small enough, then the same procedure will produce a good approximation $\tilde\Omega:=(\tilde \omega_j)_{j=1}^s$ of $\Omega$. Again, we allow $\tilde \Omega$ to have repeated terms, which can occur if multiple $\tilde\lambda_j$ have the same phase. Additionally, the choice of basis for the range of $\tilde U$ does not matter because under the map $\tilde U\mapsto \tilde U R$, 
$$
(S_0 \tilde U R)^\dagger (S_1 \tilde UR)
= R^{-1} (S_0 \tilde U)^\dagger(S_1 \tilde U)R.
$$

\section{Choice of bases}
\label{sec:basis}

\subsection{Basis for the signal subspace}

Since the eigenvalues of $(S_0 U)^\dagger (S_1 U)$ are invariant under the choice of basis for the range of $U$, it will be convenient to fix bases. From now on, pick $U$ to be the matrix
\begin{equation}
	U := \Phi G^{-1/2}, \andspace G:=\Phi^*\Phi.
\end{equation}
Let $P=U U^*$ denote the projection onto the range of $U$ and $P_\perp=I-P$.

It is not always desirable to use $U$ as the basis because $(S_0 U)^\dagger (S_1 U)$ is non-diagonal and non-normal. Using standard matrix perturbation theorems would create complications. Instead we use $\Phi$ as the basis for range of $U$ and examine the matrix
$$
\Lambda 
:=(S_0 \Phi)^\dagger (S_1 \Phi)
=\diag\big(  \{ e^{2\pi i \omega_j} \}_{j=1}^s \big).
$$
This choice of basis is perhaps counter-intuitive because the Fourier matrix $\Phi$ can be highly ill-conditioned whereas $U$ has orthonormal columns, see \cref{thm:clumps}.

\subsection{Basis for the perturbed subspace}

We pick $\tilde U$ to be an arbitrary matrix whose columns form an orthonormal basis for the leading $s$ dimensional left singular space of $\calH(\tilde y)$. We need to pick a suitable non-orthonormal basis for the range of $\tilde U$. If we were to use $\tilde UR$ as the basis and bound 
$$
\big\| (S_0 \tilde U R)^\dagger (S_1 \tilde U R) - \Lambda \big\|_2,
$$ 
then this depends on $R$ even though $R$ has no effect on the eigenvalues computed by ESPRIT. To circumvent this issue of possibly losing tightness, we need to eliminate transformations that simply change coordinates within the range of $\tilde U$. Thus, we require the basis $W$ for range of $\tilde U$ to satisfy $PW=\Phi$, or equivalently $\Phi^*(W-\Phi)=0$. This turns out to be the tangent representation, pioneered by \cite{davis1970rotation}.

\begin{lemma}[Tangent coordinates]\label{lem:transverse-basis}
	Suppose the largest principal angle $\theta$ between the true and
	empirical signal subspaces is less than $\pi/2$. Define
	\begin{equation}\label{eq:normalized-tangent}
		\begin{gathered}
			W
			:=\widetilde U(U^*\widetilde U)^{-1}G^{1/2}, \qquad
			E:=W-\Phi.
		\end{gathered}
	\end{equation}
	In particular,
	\begin{equation}\label{eq:Wformula}
		W=\widetilde U(\Phi^*\widetilde U)^{-1}G
		=\widetilde U(U^*\widetilde U)^{-1}G^{1/2}, \qquad \Phi^* E = 0.
	\end{equation}
\end{lemma}

\begin{proof}
	
	By the definition of the principal angles,
	$
	\sigma_s(U^*\widetilde U)=\cos\theta>0.
	$
	Thus $U^*\widetilde U$ is invertible, and $W$ is well-defined. Since $U=\Phi G^{-1/2}$, we have $\Phi=UG^{1/2}$ and hence
	$
	\Phi^*\widetilde U
	=G^{1/2}(U^*\widetilde U).
	$
	Both factors on the right are invertible, so
	$
	(\Phi^*\widetilde U)^{-1}
	=(U^*\widetilde U)^{-1}G^{-1/2}.
	$
	Consequently,
	$
	\widetilde U(\Phi^*\widetilde U)^{-1}G
	=\widetilde U(U^*\widetilde U)^{-1}G^{1/2}
	=W,
	$
	which proves the two expressions for $W$. Finally, using $G=\Phi^*\Phi$, we obtain
	$
	\Phi^*E
	=\Phi^*(W-\Phi)
	=(\Phi^*\widetilde U)(\Phi^*\widetilde U)^{-1}G-G
	=0.
	$
\end{proof}

Throughout the remaining document, $W$ and $E$ always refer to the matrices in this lemma. From now on, we let
$$
\Psi:=(S_0 W)^\dagger (S_1 W).
$$
Since the eigenvalues of $\Psi$ are invariant under change of basis of $\tilde U$, the tangent basis is of course not necessary. In principle, one may be able to carry out the subsequent analysis in a different basis, though a bad choice of basis may result in over-complicated formulas that could make a proof unreasonably difficult.

\subsection{Some preliminary bounds} 

We start by computing $\Psi-\Lambda$, whose spectral norm we will control later on.
\begin{lemma}
	\label{lem:errorespritpencil}
	If $S_0 W$ has full column rank, it follows that
	\begin{align*} 
		\Psi-\Lambda 
		=(S_0 W)^\dagger ( S_1 E - S_0 E \Lambda ).
	\end{align*}
\end{lemma}

\begin{proof}
	Using the fundamental identity \eqref{eq:espritfund}, we obtain the equations $S_0 W \Lambda = S_0 \Phi \Lambda + S_0 E \Lambda$ and $S_1 W = S_0 W \Lambda + S_1 E - S_0 E \Lambda$. 
	Since $S_0 W$ has linearly independent columns by assumption, we have $(S_0 W)^\dagger (S_0 W)=I$ and so
	\begin{align*}
		\Psi-\Lambda 
		&= (S_0 W)^\dagger (S_1 W) - \Lambda
		= (S_0 W)^\dagger ( S_1 E - S_0 E \Lambda).
	\end{align*}
	This completes the proof.
\end{proof}

Next, we will reduce the problem of analyzing ESPRIT to controlling the spectral norm of $\Psi-\Lambda$.

\begin{lemma} \label{lem:normtoeigs}
	If $\|\Psi-\Lambda\|_2 \leq 1/(4s)$, then $\Psi$ has $s$ nonzero eigenvalues. Moreover, 
	$$
	\md(\Omega,\tilde\Omega)
	\leq \frac 12 s \|\Psi-\Lambda\|_2. 
	$$
\end{lemma}

\begin{proof}
	Since $\|\Psi-\Lambda\|_2<1$ and $\Lambda$ is diagonal with eigenvalues $\{e^{2\pi i\omega_j}\}_{j=1}^s$, this implies $\Psi$ is invertible and has $s$ nonzero eigenvalues $\{\tilde \lambda_j\}_{j=1}^s$ counted with algebraic multiplicity. We assume without loss of generality it is best indexed to match $\{e^{2\pi i\omega_j}\}_{j=1}^s$ in the sup-norm. 
	Applying \cite[Theorem 3.3, Chapter IV]{stewart1990matrix} (which is essentially the Bauer-Fike theorem), where we importantly note that $\Lambda$ is diagonal and hence the canonical basis vectors are eigenvectors, we get
	$$
	\max_{j} \big|\tilde \lambda_j -e^{2\pi i\omega_j}\big| 
	\leq (2s-1) \|\Psi-\Lambda\|_2
	\leq \frac 12. 
	$$
	Since $\tilde \omega_j$ is defined as the phase of $\tilde \lambda_j$, basic geometric considerations implies, 
	$$
	\max_j |\tilde \omega_j - \omega_j|
	\leq \frac 1{2\pi} \arcsin\left(\big|\tilde \lambda_j -e^{2\pi i\omega_j}\big|  \right) 
	\leq \frac 14 \big|\tilde \lambda_j -e^{2\pi i\omega_j}\big|.
	$$
	Combining the above inequalities completes the proof.
\end{proof}

\section{Stability of ESPRIT in matrix form}
\label{sec:superresolution}

\subsection{A sub-optimal analysis of ESPRIT}

To control the eigenvalue perturbation of ESPRIT, we need to upper bound $\|\Psi-\Lambda\|_2$. We simply use \cref{lem:errorespritpencil} to obtain
\begin{equation}
	\label{eq:naivebound}
	\|\Psi-\Lambda\|_2
	\leq \|(S_0W)^\dagger\|_2 \| S_1 E - S_0 E \Lambda \|_2.
\end{equation}
The following lemma handles the left factor, $\|(S_0W)^\dagger\|_2$. 

\begin{lemma} \label{lem:espritleft}
	Assume that 
	\begin{equation}\label{eq:sr-noise-0}
		\|\calH(\eta)\|_2
		\leq
		\frac 1 16 \, {a_{\min} \sigma_s(S_0\Phi)\sigma_s(\Phi)}.
	\end{equation}
	Then $S_0W$ has full rank and it holds that
	\begin{equation*}
		\|(S_0W)^\dagger\|_2
		\leq \frac 2 {\sigma_s(S_0\Phi)}.
	\end{equation*}
\end{lemma}

\begin{proof}
	It is shown in \cref{lem:Enormestimate} that
	$$
	\|E\|_2
	\leq \frac{ 4 \|\calH(\eta)\|_2 }{a_{\min} \sigma_s(\Phi)}.
	$$
	Weyl's inequality applied to $S_0 W = S_0 \Phi + S_0 E$ 
	gives
	$$
	\sigma_s(S_0 W)
	\geq \sigma_s(S_0 \Phi) - \|E\|_2
	\geq \sigma_s(S_0 \Phi) - \frac{ 4 \|\calH(\eta)\|_2 }{a_{\min} \sigma_s(\Phi)}. 
	$$
	To complete the proof, we use assumption \eqref{eq:sr-noise-0}.
\end{proof}

In order to understand the main contributions of this paper, we start by presenting an estimate for ESPRIT in matrix form, which turns out to be sub-optimal.

\begin{proposition} \label{prop:suboptimalesprit}
	Assume that 
	\begin{equation}\label{eq:sr-noise}
		\|\calH(\eta)\|_2
		\leq
		\frac 1 {64s} {a_{\min} \, \sigma_s(S_0 \Phi) \sigma_s(\Phi)}.
	\end{equation}
	Then ESPRIT produces a set $\tilde\Omega$ such that
	\begin{equation*}
		\md(\Omega,\tilde \Omega)
		\leq \frac {8s \|\calH(\eta)\|_2 }{a_{\min}\sigma_s(S_0\Phi)\sigma_s(\Phi)}.
	\end{equation*}	
\end{proposition}

\begin{proof}
	It is shown in \cref{lem:Enormestimate} that
	$$
	\|E\|_2
	\leq \frac{ 4 \|\calH(\eta)\|_2 }{a_{\min} \sigma_s(\Phi)}.
	$$
	Combining this estimate with \cref{lem:espritleft} implies 
	$$
	\|\Psi-\Lambda\|_2
	\leq 2 \|(S_0W)^\dagger\|_2 \|E\|_2
	\leq \frac {16 \|\calH(\eta)\|_2 }{a_{\min} \sigma_s(S_0\Phi) \sigma_s(\Phi)}.
	$$
	This establishes that $\|\Psi-\Lambda\|_2\leq 1/(4s)$. Then applying \cref{lem:normtoeigs} finishes the proof. 
\end{proof}

If we combine \cref{prop:suboptimalesprit} with lower bounds for $\sigma_s(\Phi)$ in \cref{thm:clumps} for the clumps model \cref{def:clumps} and use that $\|\calH(\eta)\|_2\lesssim m \, \|\eta\|_\infty$, it will result in the suboptimal inequality 
\begin{equation}
	\label{eq:suboptimalclumps}
	\max_j |\omega_j - \tilde\omega_j|
	\lesssim_{s,\lambda} 
	(m \delta)^{-2\lambda +2} \, \frac {\|\eta\|_\infty}{a_{\min}}.
\end{equation} 
The main issue is that $\calH(\eta)$ also depends on $m$ and the inequality $\|\calH(\eta)\|_2\lesssim m \, \|\eta\|_\infty$ is generally sharp for deterministic $\eta$, e.g., if $\eta= c\bbone_{2m+1}$, then $\|H(\eta) \bbone_{m+1}\|_2 \asymp m \|\eta\|_\infty \|\bbone_{m+1}\|_2$. Nonetheless, compared to the main result in \cite{li2020super}, \cref{prop:suboptimalesprit} is an improvement: it has weaker noise condition and a significantly simpler proof. However, it will be subsumed by \cref{thm:espritmatrix}.

The main advantage of the proof of \cref{prop:suboptimalesprit} is that its proof does not make significant use of the tangent basis or Hankel matrix. We were able to prove the proposition using other bases beyond the tangent basis and the argument can be adapted to more general situations (this is omitted). The paper \cite{huang2026stability} proved an equivalent form of \cref{prop:suboptimalesprit} and provided improved results for ESPRIT for the multi-snapshot problem.

The main advantage of the proof of \cref{prop:suboptimalesprit} is also its main disadvantage. It is known that ESPRIT is provably sub-optimal in $m$ for the multi-snapshot version \cite{rao1989performance}, which deals with covariance matrices as opposed to Hankel. This implies that any proof for ESPRIT which is optimal in $m$ must leverage special properties of Hankel matrices and cannot be deduced from such general mechanisms.

\subsection{An informal explanation of technical ingredients}

The main inefficiency of the proof of \cref{prop:suboptimalesprit} is the naive inequality, 
\begin{equation}
	\label{eq:naive3}
	\|S_1 E - S_0 E \Lambda\|_2
	\leq 2 \|E\|_2.
\end{equation}
Indeed, we discovered there are hidden cancellations in $S_1 E - S_0 E \Lambda$ which appear in the tangent basis and when the noise matrix is Hankel. The subtlety here is that we do not claim inequality \eqref{eq:naive3} is non-sharp in $\|E\|_2$; rather that it is lossy if the end goal is an estimate in terms of $\|\eta\|_p$. 

We would like to explain how this cancellation appears, which is one of the central insights of this paper. Notice that 
$$
\|e_k^*\Phi\|_2 = \sqrt s, \quad \|e_k^*\calH(\eta)\|_2 \leq \|\eta\|_2, \quad
\|\Phi\|_2\leq \sqrt{s(m+1)}, \quad 
\|\calH(\eta)\|_2\lesssim \sqrt m \, \|\eta\|_2.
$$
For Fourier and Hankel matrices, an upper bound for a single row is $1/\sqrt m$ times smaller than an upper bound for the norm of the corresponding full matrix. That is, if each time we replace the spectral norm of a Fourier or Hankel matrix with just a row, we gain a $1/\sqrt m$ multiplicative factor. Perhaps surprisingly, this type of behavior can also be extended to more general matrices that are related to Fourier matrices. For convenience, let us define
\begin{equation}
	\label{eq:defalpha}
	\alpha
	:= \|e_m^*U\|_2.
\end{equation}
Through a connection to a powerful approximation theory result \cite{andrievskii2010polynomials}, we will prove an upper bound for $\alpha$ in \cref{thm:improved-nonharmonic}. Without explaining the details, all that is necessary right now is to remember that in examples of interest, $\alpha$ has a hidden $1/\sqrt m$ decay, which should be compared to the trivial upper bound $\alpha \leq 1$ and the improved inequality $\alpha \leq \sqrt{1-4^{-s}}$ derived in \cite{li2020super}. 

In the tangent basis, $E$ admits a clean explicit formula given in \cref{lem:Eerror3}. In the super-resolution regime, the Fourier matrix is ill-conditioned due to \eqref{eq:fouriersig}. Consequently, the order in which matrices appear in the formula for $E$ is important, and that generic approaches based on infinite series expansions like a Neumann series have limited use. Out of all the bases we tried, the tangent basis appears to admit the most tractable explicit formula for $E$. 

Returning back to \eqref{eq:naive3}, we found that that $S_1 E-S_0 E\Lambda$ has additional low-rank properties, at least in the tangent basis. To accomplish this, we carefully study a {\it Sylvester type operator} $\calT\colon \C^{(m+1)\times s} \to \C^{m\times s}$, defined as
\begin{equation}
	\calT(X):= S_1 X - S_0 X\Lambda.
	\label{eq:defsylvester}
\end{equation}

There are various hints that $\calT(E)$ is worth looking at by itself. One immediate property is that, in the tangent basis, 
$
\calT(W)
=\calT(\Phi+E)
=\calT(\Phi) + \calT(E)
=\calT(E).
$
Hence the operator $\calT$ maps a large term $W$ to $\calT(E)$, a much smaller term. Although we will not need the following result, we prove it for educational purposes. 

\begin{lemma} \label{lem:sylvestercharacterization}
	$\calT(X)=0$ if and only if $X=\Phi D$ for some diagonal $D$.
\end{lemma}

\begin{proof}
	For the converse direction, suppose $X=\Phi D$ for a diagonal $D$. Using that diagonal matrices commute and the fundamental shift identity \eqref{eq:espritfund}, we see that 
	\begin{align*}
		\calT(X)
		=S_1 \Phi D - S_0 \Phi D\Lambda 
		= S_1 \Phi D - S_0 \Phi \Lambda D 
		=0.
	\end{align*}
	For the forward direction, suppose $\calT(X)=0$. Then examining the $j,k$-th entry of $S_1 X - S_0 X\Lambda$ tells us that $X_{j+1,k}=X_{j,k} e^{2\pi i\omega_k}$. This is a recurrence relation and tells us that 
	$$
	X_{j,k}=e^{2\pi i j\omega_k} X_{0,k}.
	$$
	Hence, $X=\Phi D$ where $D=\diag(\{X_{0,k}\}_{k=1,\dots,s})$. 
\end{proof}

A less immediate property is a summation by parts formula that uses properties of Hankel matrices. Define the vectors 
\begin{equation}
	\eta_-:=[\eta_0,\dots,\eta_{m-1}]^\top, \andspace \eta_+:=[\eta_{m+1},\dots,\eta_{2m}]^\top. \label{eq:etaplusminus}
\end{equation}
A special case of \cref{lem:hankelshift} is the formula,
\begin{equation*}
	\calT(\calH(\eta) \overline W)
	= \eta_+e_m^* \overline W - \eta_-e_0^* \overline W \Lambda -  \big( S_0 \calH(\eta) S_1^* \big) \,  \overline{\calT(E)}\, \Lambda.
\end{equation*}
The term, $\eta_+e_m^* \overline W - \eta_-e_0^* \overline W \Lambda$, is precisely a boundary term that comes from the summation by parts and the remaining bulk term $\big( S_0 \calH(\eta) S_1^* \big) \,  \overline{\calT(E)}\, \Lambda$ contains $\calT(E)$ itself, which we will be able to absorb into $\calT(E)$. In \cref{sec:formulasappendix}, we derive numerous other formulas and control their spectral norms. 

The strategy of our refined estimate for $\|\calT(E)\|_2$ is as follows. In the tangent basis, we provide an explicit formula for $E$ in \cref{lem:Eerror3}. This allows us to calculate $\calT(E)$, summarized in \cref{lem:TEformula}. This formula consists of a lower order bulk term and several low rank terms, where each one can be expressed as a sum of outer products involving boundary rows or columns. We then carefully bound each term, leveraging the property that rows of certain special matrices are $1/\sqrt m$ smaller than their full matrix. This yields the additional $1/m=(1/\sqrt m)^2$ decay that was missing from prior analyses of ESPRIT.

\subsection{An optimal analysis of ESPRIT}

Our main results require us to assume that 
\begin{equation}
	\label{eq:sr-noise-2}
	\|\eta\|_2
	\leq
	\frac{a_{\min}\sigma_s(S_0\Phi) \sigma_s(\Phi)\sigma_s(S_0U)}{1280s \sqrt{m+1}}.
\end{equation}
Although this is stronger than \eqref{eq:sr-noise}, it will turn out to have the same dependence up to constants. The following result is proved in \cref{proof:residual}. 

\begin{lemma}\label{lem:espritright}
	Under noise condition \eqref{eq:sr-noise-2},
	\begin{equation*}
		\|\calT(E)\|_2\leq\frac{80 \alpha }{a_{\min} \, \sigma_s(S_0 U) \sigma_s(\Phi)}
		\Big(\|\eta\|_2+ \alpha \|\calH(\eta)\|_2 \Big).
	\end{equation*}
\end{lemma}

\cref{lem:espritleft,lem:espritright} immediately imply the following theorem. 

\begin{theorem}[Stability of ESPRIT, matrix form] \label{thm:espritmatrix}
	Let $m \geq s \geq 1$ and $\Omega\subset\T$ a subset of cardinality $s$. Suppose the noise condition \eqref{eq:sr-noise-2} holds. Then ESPRIT produces a $\tilde \Omega$ of cardinality $s$ such that
	$$
	\md(\Omega, \tilde \Omega)
	\leq 
	\frac{80 s \alpha\big(  1+ \alpha \sqrt{m+1}\big)}
	{\sigma_s(S_0U)}
	\frac{\|\eta\|_2}{a_{\min}\sigma_s(S_0\Phi)\sigma_s(\Phi)}.
	$$
\end{theorem}

\begin{proof}
	Since \eqref{eq:sr-noise-2} implies \eqref{eq:sr-noise}, the leading $s$-dimensional singular subspace of $\calH(y+\eta)$ is well-defined, the tangent basis $W=\Phi+E$ exists, and $S_0W$ has full column rank. Using \cref{lem:espritleft,lem:espritright} and that $\|\calH(\eta)\|_2\leq \sqrt{m+1} \, \|\eta\|_2$, we deduce
	\begin{align*}
		\|\Psi-\Lambda\|_2
		&\leq 
		\frac{160 \, \alpha \big(1+ \alpha \sqrt{m+1}\big)}
		{\sigma_s(S_0U)}
		\frac{\|\eta\|_2}{a_{\min}\sigma_s(S_0\Phi)\sigma_s(\Phi)}.
	\end{align*}
	In particular, the noise condition \eqref{eq:sr-noise-2} and the trivial inequality $\alpha\leq 1$ provides
	$$
	\|\Psi-\Lambda\|_2
	\leq \,
	\frac{\alpha}
	{8s} \left( \frac 1 {\sqrt{m+1}} + \alpha \right)
	\leq \frac 1{4s}.
	$$
	Using \cref{lem:normtoeigs} completes the proof. 
\end{proof}

Comparing \cref{prop:suboptimalesprit} and \cref{thm:espritmatrix}, it is not yet entirely clear that the latter is stronger. After we show that $\alpha$ has a $1/\sqrt m$ decay, since $\|\calH(\eta)\|_2\leq \sqrt{m+1}\, \|\eta\|_2$, we will see that the theorem has an additional $1/m$ factor compared with the worst-case estimate obtained from the proposition.

\section{Optimal rates under deterministic noise}
\label{sec:optimalratenoise}

\subsection{Review of Fourier matrices and low density sets}
Recall that $\Phi_m:=\Phi_m(\Omega)=S_0\Phi$ is the Fourier matrix with $m$ rows and columns indexed by $\Omega$. There are numerous lower bounds for $\sigma_s(\Phi_m)$ in the super-resolution regime. We will use results from \cite{li2025multiscale,li2025new}, which are the most general bounds that still retain sharpness in parameters for special cases. Such estimates are interesting when the set $\Omega$ has low density, as formalized in the following definitions.

\begin{definition}[Local sparsity]
	Let $\tau \in (0,1/2]$ and $\Omega\subset \T$ be a nonempty finite set. The local sparsity of $\Omega$ at scale $\tau$ is defined as the integer
	$$
	\nu(\tau,\Omega):=\max_{\omega\in \Omega} |\{ \omega' \in \Omega\colon |\omega-\omega'|_{\T}\leq \tau \} |. 
	$$
\end{definition}

\begin{definition}[Density criterion] \label{def:lowdensity}
	For a finite set $\Omega$, $\beta\geq 1$, integer $m\geq 1$, and $\tau \in (0,1/2]$, we say $\Omega$ satisfies the $(m,\tau,\beta)$ density criterion if
	$
	\beta \nu(\tau,\Omega)\leq m \tau .
	$ 
\end{definition}

Notice that $\nu(\tau,\Omega)/(2\tau)$ is precisely the maximum density of $\Omega$ over neighborhoods of radius $\tau$ centered at points of $\Omega$. The density criterion roughly states that $\Omega$ is not too dense at this scale. If $m\geq 2\beta s$, then the density criterion is trivially satisfied for $\tau=1/2$. For various interesting sets, we can set $\tau$ to be smaller. We will state the following theorem, which is a special case of a highly general result \cite[Theorem 1]{li2025multiscale}.

\begin{theorem}[Theorem 1 in \cite{li2025new}] \label{thm:main1d}
	For any $s\geq 1$, $m\geq 6s$, and $\Omega=\{\omega_j\}_{j=1}^s$, there are explicit $C>0$ and $c\in (0,1)$ such that if $\Omega$ satisfies the $(m,\tau,3)$ density criterion for some $\tau$, then letting $\nu:=\nu(\tau,\Omega)$,
	$$
	\sigma_s(\Phi_m)
	\geq C c^\nu \sqrt{\frac{m}{s \nu}} \min_{k\in \{1,\dots, s\}} \left\{ \prod_{0<|\omega_j-\omega_k|\leq \tau/2} \tau^{-1} |\omega_j-\omega_k| \right\}.
	$$
\end{theorem}

Under the additional hypothesis that $m\geq 6s$, \cref{thm:main1d} tells us that if $\Omega$ has sufficiently low density at scale $\tau$, then $\sigma_s(\Phi_m)$ is controlled by a product term is taken only over $0<|\omega_j-\omega_k|\leq \tau/2$. This is a localization phenomenon, and the only requirements is the density criterion holds. This may be surprising because the Fourier transform is a global operator that depends on all of $\Omega$, not just a subset of it. Since the density criterion always holds for $\tau=1/2$, the theorem is applicable to all $\Omega$ and is thus a universal estimate.

\cref{thm:main1d} highlights how $\sigma_s(\Phi_m)$ depends on the multiscale structure of $\Omega$. The coarsest scale is $\tau/2$ and interactions between $\omega_j$ and $\omega_k$ that are further apart than $\tau/2$ only influence $\sigma_s(\Phi_m)$ through $\nu$. Finer scales are defined as $2^{-\ell} \tau$ for $\ell\geq 2$. The theorem shows that interactions between elements in $\Omega$ at finer scales dominate the behavior of $\sigma_s(\Phi)$. 

While the preceding theorem is general, we can consider a special case that is often considered in the super-resolution literature.

\begin{definition}[Separated clumps] \label{def:clumps}
	We say that $\Omega\subset \T$ consists of separated clumps with parameters $(m,s,\lambda,\delta)$ if $\Omega$ has cardinality $s$ and there are disjoint subsets $\Omega_1,\dots,\Omega_r$ each of diameter at most $1/m$ such that
	\[
	\Delta(\Omega)\geq \delta, \qquad
	\Omega
	= \Omega_1 \cup\cdots \cup \Omega_r, \qquad
	\lambda = \max_j|\Omega_j|,  \qquad
	\min_{j\ne k} \dist(\Omega_j,\Omega_k) > \frac{3\lambda}m.
	\]
	The last requirement is vacuous if $r=1$.
\end{definition}

It will not be hard to show that if $\Omega$ consists of separated clumps, then $\nu(\tau,\Omega)=\lambda$ when $\tau=3\lambda/m$ and hence $\tau$ is the right scale at which to apply the low-density framework. 

\begin{theorem}[Corollary 1\footnote{The original reference only considers the case $s\geq 2$, because the $s=1$ case is trivially fulfilled due to $\sigma_s(\Phi_m)\geq \sqrt m$. For ease of readability and use, we have included the trivial $s=1$ in the statement hypothesis.} in \cite{li2025multiscale}] \label{thm:clumps}
	There are absolute constants $C>0$ and $c\in (0,1)$ such that the following hold. Suppose $s\geq 1$, $m\geq 6s$, and $\Omega$ consists of separated clumps with parameters $(m,s,\lambda,\delta)$ for some $\lambda\geq 1$ and $0<\delta\leq 1/m$. Then
	$$
	\sigma_s(\Phi_m)
	\geq C \sqrt{\frac ms} \, (c m\delta)^{\lambda-1}. 
	$$ 
\end{theorem}

\subsection{An improved nonharmonic uncertainty principle}

Recall the definition of $\alpha$ in \eqref{eq:defalpha}. It was shown in our prior work \cite{li2020super} that 
\begin{equation}
	\label{eq:rowsofU}
	\alpha=\|e_m^*U\|_2
	=\sqrt{1-\sigma_s(S_0U)^2}
	=\|e_0^*U\|_2
	=\sqrt{1-\sigma_s(S_1U)^2}.
\end{equation} 
We need to lower bound $\sigma_s(S_0U)$ (hence upper bound $\alpha$) accurately in order to deal with the terms that appear in \cref{thm:espritmatrix}. In our previous paper, we showed that 
\begin{equation}
	\label{eq:extremal}
	\alpha^2
	=\sup_{\mu\ne 0\colon \supp(\mu)\subset \Omega} \frac{|\hat\mu(0)|^2}{\sum_{k=0}^m |\hat\mu(k)|^2}.
\end{equation}
Here, $\hat \mu\colon \R\to\C$ is an exponential sum defined as $\hat\mu(t):=\int_\T e^{2\pi i t\omega} \, d\mu(\omega)$. Getting an upper bound for $\alpha$ then tells us how much energy can be contained at time $k=0$ relative to its total energy on $\{0,\dots,m\}$, which is an uncertainty principle type of statement.

In our previous work \cite{li2020super}, we found connections between $\sigma_s(S_0U)$ and polynomials with small norms, summarized in \cref{lem:nonharmoinccombined}. To show the existence of polynomials with optimally small norms, we require a remarkable construction of Andrievskii and Blatt \cite{andrievskii2010polynomials} stated in the following theorem. 

\begin{theorem}[Theorem 1 in \cite{andrievskii2010polynomials}]
	\label{thm:andrievskii}
	Fix any $\beta>1$, $s\geq 1$, $m\geq \beta s$, and $\Omega=\{\omega_j\}_{j=1}^s\subset\T$  such that
	$
	\Delta(\Omega) \geq {\beta}/m.
	$
	Then there exist a constant $C_\AB(\beta)>0$ depending only on $\beta$ and a degree $m$ monic polynomial $P$ on $\C$ such that $P(e^{2\pi i \omega_j})=0$ for each $j$ and 
	$$
	\max_{|z|=1} |P(z)| \leq 1 + C_\AB(\beta) \frac s m. 
	$$
\end{theorem}

The thrust of \cref{thm:andrievskii} is the sup-norm of $P$ on the circle is well-controlled and behaves better as $m/s$ increases. This theorem builds upon prior work on this problem, see \cite{lachance1979inequalities,halasz1983first,totik2007polynomials,andrievskii2010polynomials}. Throughout, we let $C_\AB(\beta)$ denote the implicit constant in \cref{thm:andrievskii}. The following theorem is proved in \cref{proof:improved-nonharmonic}.

\begin{theorem} 
	\label{thm:improved-nonharmonic}
	Fix any $\beta>2$, $s\geq 1$, and $m\geq 2\beta s$. Suppose $\Omega\subset\T$ is a set of cardinality $s$ such that for some $\tau\in (0,1/2]$, the $(m,\tau,\beta)$ density criterion holds. Let $\nu:=\nu(\tau,\Omega)$ and $U=\range(\Phi(\Omega))\subset \C^{m+1}$ be the associated subspace. Then
	\begin{equation*} 
		\sigma_s(S_0 U)^2
		\geq \exp \left(-{4C_\AB(\beta/2) \nu s}/m \right), \qquad 
		\alpha^2
		\leq \frac{4C_\AB(\beta/2) \nu s }m.
	\end{equation*}
\end{theorem}

\subsection{Stability of ESPRIT for super-resolution}

We are now in position to state our first main theorem for ESPRIT in the super-resolution regime. At this point, we can specialize \cref{thm:espritmatrix} for any $\Omega$ that has low density since both \cref{thm:main1d,thm:improved-nonharmonic} are applicable at this level of generality. 

For the sake of presentation, we will consider the example of separated clumps, which is more concrete and still general enough to illustrate the power of this theory. 

\begin{theorem}[Deterministic ESPRIT for separated clumps]
	\label{thm:ESPRITclumps}
	There are absolute constants $C_1,C_2>0$ and $c\in (0,1)$ such that the following hold. Assume $\Omega$ consists of separated clumps with parameters $(m,s,\lambda,\delta)$ for some $s\geq 1$, $m\geq 6s$, $\lambda\geq 1$, $0<\delta\leq 1/m$.
	Then for any $\eta\in\C^{2m+1}$ and $p\in [2,\infty]$ such that 
	\begin{equation}\label{eq:clump-noise}
		\|\eta\|_p
		\leq
		\frac{C_1}{s^2} \, a_{\min} \,  m^{1/p} \, (c m\delta)^{2\lambda-2},
	\end{equation}
	ESPRIT produces a $\tilde\Omega$ of cardinality $s$ such that 
	\begin{equation}\label{eq:clump-rate}
		\md(\Omega, \tilde \Omega)
		\leq C_2 s^3 \lambda (cm\delta)^{-2\lambda+2} \frac{\|\eta\|_p}{a_{\min} m^{1+1/p}}.
	\end{equation}
\end{theorem}

\begin{proof}
	Under the separated clumps assumption, $\Omega$ satisfies the $(m,3\lambda/m,3)$ density criterion and $\nu(3\lambda/m,\Omega)=\lambda$. \cref{thm:improved-nonharmonic} is applicable and using the assumption that $m\geq 6 s$, we see that
	\begin{equation} 
		\label{eq:U0help}
		\alpha^2
		\leq \frac{4C_\AB(3/2) \lambda s }m, \qquad 
		\sigma_s(S_0 U)^2
		\geq \exp(-2C_{\AB}(3/2)\lambda/3).
	\end{equation}
	The assumptions of \cref{thm:clumps} also hold. Let $C$ and $c$ be the constants from that theorem. Since $\Phi_m=S_0\Phi$ is a sub-matrix of $\Phi$ (which has $m+1$ rows), 
	\begin{equation} \label{eq:fouriermatrixhelp}
		\sigma_s(\Phi)
		\geq \sigma_s(S_0\Phi)
		\geq C \sqrt{\frac ms} \, (c m\delta)^{\lambda-1}.
	\end{equation}
    Note the exponential growth in $\lambda$ in the lower bounds for $1/\sigma_s(S_0U)^2$ and $\sigma_s(\Phi)$ can be absorbed together into a single exponential. Next we argue that the assumed noise condition \eqref{eq:clump-noise} implies inequality \eqref{eq:sr-noise-2}. This is indeed the case because due to \eqref{eq:U0help} and \eqref{eq:fouriermatrixhelp},  for sufficiently small absolute $C_1>0$ in \eqref{eq:clump-noise},
	$$
	\|\eta\|_2
	\leq (2m+1)^{1/2-1/p}\|\eta\|_p
	\leq
	\frac{a_{\min}\sigma_s(\Phi)\sigma_s(S_0\Phi) \sigma_s(S_0U)}{1280 s \sqrt{m+1}}.
	$$
	Now we can apply \cref{thm:espritmatrix}. By using \eqref{eq:U0help} and \eqref{eq:fouriermatrixhelp}, we see that
	\begin{align*}
		\md(\Omega, \tilde \Omega)
		&\leq 
		\frac{80 s\alpha \big(1+ \alpha \sqrt{m+1}\big)}
		{\sigma_s(S_0U)}
		\frac{\|\eta\|_2}{a_{\min}\sigma_s(S_0\Phi)\sigma_s(\Phi)} \\
		&\leq C_2\lambda s^3 (cm\delta)^{-2\lambda+2} \frac{\|\eta\|_p}{a_{\min} m^{1+1/p}}.
	\end{align*}
	This completes the proof. 
\end{proof}

\begin{remark}[Optimality of ESPRIT for $\ell^p$ noise with $p\geq 2$]
	\cref{thm:ESPRITclumps}, together with a minimax lower bound in \cref{thm:minimax}, will certify that ESPRIT is optimal in $m$, $\delta$, and $\|\eta\|_p$ for $p\in [2,\infty]$ over the class of separated clumps. We can also argue that noise condition \eqref{eq:fouriermatrixhelp} is as weak as possible. If we want $\md(\Omega,\tilde\Omega)\leq \epsilon \delta$ for a $\epsilon$ of our choice, which is a natural condition for ESPRIT to be successful, then according to \eqref{eq:clump-rate}, it suffices to assume 
    $$
    \|\eta\|_p \lesssim \frac \epsilon  {s^3 \lambda} a_{\min} m^{1/p} (cm\delta)^{2\lambda-1}.
    $$
    This condition is stronger than \eqref{eq:clump-noise} and is exactly the noise threshold predicted by the lower bound in \cref{thm:minimax}. 
\end{remark}

For completeness, the following theorem specializes \cref{thm:espritmatrix} to the well-separated case where $\Delta\gg 1/m$.

\begin{theorem}[Deterministic ESPRIT for well-separated case]
	\label{thm:separated}
	Let $\beta>1$, $c_\beta :=1-\beta^{-1}$, and
	$m\geq \max\{\beta s,\lceil 2s/c_\beta\rceil\}$. There are absolute constants $C_1,C_2>0$ such that for any $\Omega\subset\T$ of cardinality $s$ such that $\Delta(\Omega)\geq\beta/m$, the following hold. For any $\eta\in\C^{2m+1}$ and $p\in [2,\infty]$ such that 
	\begin{equation}\label{eq:separated-noise}
		\|\eta\|_p
		\leq \frac{C_1 c_\beta}{s}  \, a_{\min} \, m^{1/p},
	\end{equation}
	ESPRIT produces a $\tilde \Omega$ of cardinality $s$ such that
	\begin{align*}
		\md(\Omega,\tilde\Omega)
		\leq \frac{C_2 s^2}{c_\beta^2} \frac{\|\eta\|_p}{a_{\min} m^{1+1/p}}.
	\end{align*}
\end{theorem}

\begin{proof}
	By \cite[Section 4.2 and equation (55)]{aubel2017vandermonde}, 
	\begin{equation}
		\label{eq:AB}
		\sigma_s(\Phi)^2
		\geq c_\beta(m+1).
	\end{equation}
	Utilizing \eqref{eq:rowsofU} and \eqref{eq:AB}, we see that
	$$
	\alpha^2
	=\|e_m^*U\|_2^2
	=\|e_m^* \Phi G^{-1/2}\|_2^2
	\leq \|e_m^* \Phi\|_2^2 \|G^{-1/2}\|_2^2
	\leq \frac 1 {c_\beta} \frac{s}{m+1}.
	$$
	Under our hypothesis that $m\geq \lceil 2s/c_\beta\rceil$, this inequality also implies $\sigma_s(S_0U)^2\geq 1/2$.	Thus, the noise condition \eqref{eq:separated-noise} implies requirement
	\eqref{eq:sr-noise-2} for a sufficiently small $C_1$ because
	$$
	\|\eta\|_2
	\leq (2m+1)^{1/2-1/p} \|\eta\|_p
	\leq  \frac{a_{\min}\sigma_s(S_0\Phi) \sigma_s(\Phi)\sigma_s(S_0U) }{1280s \sqrt{m+1}}.
	$$ 
	\cref{thm:espritmatrix}
	then implies the claimed bound on $\md(\Omega,\tilde\Omega)$ because 
	\begin{align*}
		\md(\Omega,\tilde\Omega)
		\leq \frac{80 s\alpha(1+ \alpha\sqrt{m+1})}
		{\sigma_s(S_0U)} \frac{\|\eta\|_2}{ a_{\min}\sigma_s(S_0\Phi)\sigma_s(\Phi)}
		\lesssim \frac{s^2}{c_\beta^2} \frac{\|\eta\|_p}{a_{\min} m^{1+1/p}}.
	\end{align*}
	This completes the proof.
\end{proof}

\begin{remark}[Optimality of ESPRIT for $\ell^p$ noise with $p\geq 2$]
	Minimax lower bounds for $\ell^p$ noise under a separation condition $\Delta\geq 4/m$ were derived in \cite{fannjiang2026optimality}, which compared to \cref{thm:separated} imply the following. Condition \eqref{eq:separated-noise} is the critical scaling such that the problem is well-posed; that is, if either $C_1$ is made too big or $(m+1)^{1/p}$ was replaced with $(m+1)^{1/p+\epsilon}$ for any $\epsilon>0$, the recovery problem is ill-posed for $m$ sufficiently large, see \cite{fannjiang2026optimality}. Additionally, under deterministic noise measured in $\ell^p$ norm, the conclusion of \cref{thm:separated} is optimal in $\|\eta\|_p$ and $m$ for all $p\in [2,\infty]$. However, it has a $s^2$ factor, whereas the minimax rate does not depend on $s$. Whether or not ESPRIT is optimal in $s$ is beyond the scope of this paper.
\end{remark}

\subsection{Optimality of ESPRIT for super-resolution}
The following theorem is our minimax lower bound for the separated clumps model. 

\begin{theorem}[Minimax lower bound for separated clumps] \label{thm:minimax}
	Let $\lambda\ge 2$, $s\geq \lambda$, $m\ge 6s$, and $0<(\lambda-1)\delta\le1/m$.  Let $\calC$ be the class of measures $\mu$ such that $\supp(\mu)$ consists of separated clumps with parameters $(m,s,\lambda,\delta)$ and the amplitudes $a$ of $\mu$ satisfy $|a_j|\geq a_0>0$. Then for any $p\in [1,\infty]$,
	\begin{equation}\label{eq:lower}
		R_p(\epsilon, \mathcal C)\ge\min\left\{\frac\delta 8,\frac{c_\lambda \epsilon}{a_0 m^{1+1/p}}(m\delta)^{-2\lambda+2}\right\}
	\end{equation}
	for constant $c_\lambda>0$  depending on $\lambda$ only. 
    In particular, the minimax error is at least $\delta/8$ unless 
    $
    \epsilon
    \lesssim_\lambda a_0 m^{1/p} (m\delta)^{2\lambda-1}.
    $
\end{theorem}

\begin{proof}
	Consider the set $\Omega := \{k\delta\}_{k=0}^{\lambda-1}$. Let $0<t\le\delta/4$ which will be chosen later, and let $\Omega_t:= \Omega + t$. Take $\{\xi_j\}_{j=0}^r=\Omega\cup \Omega_t$ where $r:=2\lambda-1$, $\xi_{2j}=j\delta$, $\xi_{2j+1}=j\delta+t$ for $0\le j<\lambda$. Our strategy is to construct two positive measures $\mu$ and $\mu_t$ supported in $\Omega$ and $\Omega_t$ respectively such that $\calF_m$ applied to them are close together in $\ell^p$. To do that, we require a few inequalities. 	
	
	Define 
	\[
	w_j:=\prod_{k\ne j}(\xi_j-\xi_k)^{-1}, \qquad \ell_j(x):=\prod_{k\ne j} (x-\xi_k). 
	\]
	Here, $w\in \R^{r+1}$ are the barycentric weights and $\{w_j \ell_j\}_{j=0}^r$ are the usual Lagrange polynomials. For any function $f$ that is $r$ times continuously differentiable, the Lagrange interpolation polynomial of the data $\{(\xi_j,f(\xi_j))\}_{j=0}^r$ is
	\[
	P(x)=\sum_{j=0}^r w_jf(\xi_j) \ell_j(x).
	\]
	Each $\ell_j$ is monic of degree $r$, so the coefficient of $x^r$ in $P(x)$ is $\sum_{j=0}^r w_j f(\xi_j)$. In the Newton form of the same interpolating polynomial, this coefficient is the divided difference $f[\xi_0,\ldots,\xi_r]$. Hence
	\begin{equation}\label{eq:dd}
		f[\xi_0,\ldots,\xi_r]=\sum_{i=0}^r w_if(\xi_i).
	\end{equation}
	By the Hermite--Genocchi formula \cite[Theorem 7.12]{DeuflhardHohmann2003}, with $u_0=1-\sum_{j=1}^r u_j$, 
	\begin{equation}\label{eq:hg}
		f[\xi_0,\ldots,\xi_r]=\int_{\substack{u_1,\ldots,u_r\ge0\\u_1+\cdots+u_r\le1}}f^{(r)}\left(u_0\xi_0+\sum_{j=1}^r u_j\xi_j\right)\,du_1\cdots du_r.
	\end{equation}
	Note that the region of integration is a simplex with volume $1/r!$. Using \eqref{eq:dd} and \eqref{eq:hg} for $f(\xi)=e^{2\pi ik\xi}$, $f^{(r)}(\xi)=(2\pi ik)^r e^{2\pi ik\xi}$, we get
	\begin{equation}\label{eq:fourier}
		\Bigg|\sum_{j=0}^r w_j e^{2\pi i k\xi_j}\Bigg|\le \frac{(2\pi k)^r}{r!}. 
	\end{equation}
	
	We next control $|w_j|$. One factor in the denominator of $|w_j|$ has modulus $t$. The remaining $r-1$ factors are on the order of $\delta$. For each $j$, we arrive at the inequality
	$
	t\delta^{r-1}|w_j|\asymp_\lambda 1.
	$
	We are now in position to construct our two measures. Notice the sign of $w_j$ alternates in $j$. Let $\nu$ and $\nu_t$ be positive measures supported in $\Omega$ and $\Omega_t$ respectively, such that 
	$$
	\nu_t-\nu
	=\sum_{j=0}^r C_\lambda a_0 t\delta^{r-1} w_j \delta_{\xi_j},
	$$
	  where $C_\lambda$ is chosen appropriately so that $C_\lambda a_0 t\delta^{r-1} |w_j| \geq a_0$. 
         
    In general $\nu$ does not have $s$ atoms, so we define 
    $$
    \mu:=\nu+\sum_{j=1}^{s-\lambda} a_0\delta_{\gamma_j}, \qquad 
    \mu_t:=\nu_t+\sum_{j=1}^{s-\lambda} a_0\delta_{\gamma_j},
    $$
    where $\{\gamma_j\}_{j=1}^{s-\lambda}$ are chosen appropriately so that the supports of $\mu$ and $\mu_t$ consist of separated clumps with parameters $(m,s,\lambda,\delta)$. To see why this is possible, notice that 
    $$
    \Omega\cup\Omega_t\subset [0,\tfrac 1 m+t]\subset [0,\tfrac 1m+\tfrac 1{4m}].
    $$
 \commentout{   For arbitrarily small $\epsilon>0$ which will be selected later, let $N$ be number of open intervals in $\T$ of length $(3\lambda+1+\epsilon)/m$ which can be packed into the interval $[(1+1/4)/m,1-3\lambda/m-\epsilon/m]$. This is relevant because for each closed interval of length $(3\lambda+1+\epsilon)/m$, we can create a clump with cardinality up to $\lambda$ such that the resulting clumps are separated by $(3\lambda+\epsilon)/m$ and the diameter of each clump is at most $1/m$. The maximum number of elements created this way is 
    $$
    N\lambda = \left\lfloor \frac {m-1-1/4-3\lambda -\epsilon} {3\lambda +1 + \epsilon} \right\rfloor \lambda.  
    $$
    Using that $m\geq 8s$ and $s\geq \lambda \geq 2$, and selecting $\epsilon=1/(4s)$, some elementary inequality show that $N\lambda \geq s-\lambda$. This proves that $\{\gamma_j\}_{j=1}^{s-\lambda}$ can be chosen so that $\mu,\mu_t\in \calC$.  }
    If $s=\lambda$, no padding is needed. Otherwise put
$\rho=\lceil s/\lambda\rceil\ge2$. Since
\[
  2s\ge 2((\rho-1)\lambda+1)
     = \rho(\lambda+1)+(\rho-2)(\lambda-1)
     \ge \rho(\lambda+1),
\]
the hypothesis $m\ge6s$ gives $m\ge \rho(3\lambda+3)$.
Starting at $5/(4m)$, lay out $\rho-1$ consecutive intervals of
length $(3\lambda+2)/m$. Their rightmost endpoint is at most
$1-(3\lambda+1)/m$, since
\[
  \rho(3\lambda+2)+\tfrac14 \le m.
\]
Partition the $s-\lambda$ additional nodes into $\rho-1$ nonempty
groups of at most $\lambda$ nodes each. In each interval, place
one group in its rightmost subinterval of length $1/m$, with
consecutive nodes spaced by $\delta$. This is possible because
$(\lambda-1)\delta\le 1/m$. Each interval leaves a gap of at
least $(3\lambda+1)/m$ on its left, and the same gap is available
across the origin. Since $\Omega\cup\Omega_t\subset[0,5/(4m)]$,
both padded supports satisfy \cref{def:clumps}.
        
    It follows from H\"older's inequality, linearity of the Fourier transform, and \eqref{eq:fourier} that
	\begin{equation}
		\begin{split}
			\|\calF_m(\mu)-\calF_m(\mu_t)\|_p
			&\le (2m+1)^{1/p} \|\calF_m(\nu)-\calF_m(\nu_t)\|_\infty \\ 
            &\leq C_\lambda a_0 m^{1+1/p} t(m\delta)^{2\lambda-2}.
		\end{split} \label{eq:mainbound}
	\end{equation}
	For any $\epsilon>0$, let
	\begin{equation}\label{eq:tchoice}
		t=\min\left\{\frac\delta 4,\frac{2\epsilon}{C_\lambda a_0 m^{1+1/p}}(m\delta)^{-2\lambda+2}\right\},
	\end{equation}
	Note that $y=\calF_m(\mu)$ and $y_t=\calF_m(\mu_t)$ are two observations from $\mu,\mu_t\in \calC$ and inequality \eqref{eq:mainbound} and choice \eqref{eq:tchoice} implies $\|y-y_t\|_p\le 2\epsilon$. We can construct the adversarial noise $\eta := (y-y_t)/2$ with $\|\eta\|_p\leq \epsilon$ such that $y-\eta = y_t+\eta$ yield the same noisy measurements so $\mu$ and $\mu_t$ are indistinguishable. Yet, since $t\leq \delta/4$, the matching distance between $\Omega$ and $\Omega_t$ is precisely $t$. Thus, the minimax error exceeds $t/2$. This completes the proof.
\end{proof}

\begin{remark}[Comparison with continuous-band minimax bounds]
\label{sec:comparison}
Reference
\cite[Definition 2.5]{batenkov2021super}
considers a discrete measure supported in $\Omega=\{\omega_j\}_{j=1}^s\subset \R$ and observe the Fourier transform
of the corresponding measure throughout the \emph{continuous} interval $[-m,m]$ with noise uniformly bounded by $\varepsilon$. For fixed $\lambda$, $h$, $T$, $\tau$, and $\rho$, assume that: a single cluster $\Omega_0\subset\Omega$ contains
$\lambda\ge2$ nodes with pairwise distances in $[\tau h,h]$, and the distance between any $\omega_j\in \Omega\setminus \Omega_0$ and $\omega_k\in \Omega$ for $j\ne k$ lies in the interval $[\rho T,T]$. 
Our separated clumps requirement in \cref{def:clumps} is more general, as it allows several clumps where each one contains at most $\lambda$ nodes, and the minimum separation may be arbitrarily small relative to the clump diameter. 

Our minimax lower bound in \cref{thm:minimax} has the sufficient and natural sampling complexity condition $m\ge 6s$. A stronger restriction is present in \cite[Theorem 2.8]{batenkov2021super}. That result requires the bandwidth to satisfy
$
{c_1}/{(\rho T)}\le m\le {c_2}/{h},
$
where the constants $c_1$ and $c_2$  depend on $s$, $\lambda$, and $a$. If $\Omega\subset \T$, then necessarily $\rho T\leq 1/(s-\lambda+1)$ and $m \gtrsim c_1 (s-\lambda+1)$. Since $c_1$ is allowed to depend on $s$, the above implication does not establish a linear in $s$ sampling threshold.

As for their conclusions, our \cref{thm:minimax} and \cite[Theorem 2.8]{batenkov2021super} provide the same scaling in $m$, $\delta$, and noise, when measured in the $\ell^\infty$ norm. Additionally, our minimax theorem covers the range $p\in [1,\infty)$ for the lower bound. Finally the minimax upper bound in our theorem is attained by ESPRIT.
\end{remark}

\appendix

\section{Basic properties of the tangent basis} 

The noiseless Hankel matrix of the data $\calH(y)$ can be factorized as
\[
\calH(y)
=\Phi A \Phi^\top, \quad A:=\diag(a).
\]
Consequently
$\sigma_s(\calH(y))\geq a_{\min}\sigma_s(\Phi)^2$.
For the preliminary estimates below it is enough to assume that 
\begin{equation}\label{eq:operator-small}
\|\calH(\eta)\|_2
\leq\frac{1}{16}a_{\min}\sigma_s(\Phi)^2.
\end{equation}
We will not mention when this is explicitly used. Weyl's inequality then gives
\[
\sigma_s(\widetilde H)\geq a_{\min}\sigma_s(\Phi)^2-\|\calH(\eta)\|_2,
\qquad
\sigma_{s+1}(\widetilde H)\leq\|\calH(\eta)\|_2.
\]
Thus the leading singular subspace is separated from the rest.

Because $\widetilde H$ is complex symmetric, we may choose leading
Takagi vectors satisfying
\begin{equation}\label{eq:takagi2}
	\widetilde H\overline{\widetilde U}
	=\widetilde U\widetilde\Sigma,
\end{equation}
where $\widetilde\Sigma$ is the diagonal matrix containing the top $s$ singular values of $\tilde H$. Projecting onto the
orthogonal complement of the true signal subspace gives
\[
P_\perp\widetilde U\widetilde\Sigma
=P_\perp \calH(\eta)\overline{\widetilde U},
\]
and hence
\begin{equation*}
	\|P_\perp\widetilde U\|_2
	\leq\frac{\|\calH(\eta)\|_2}
	{a_{\min}\sigma_s(\Phi)^2-\|\calH(\eta)\|_2}.
\end{equation*}
The left side is sine of the largest principal angle between $U$ and $\tilde U$, so the tangent basis exists under condition \eqref{eq:operator-small}. Since $\|E G^{-1/2}\|_2=\tan(\theta)$ where $\theta$ is the largest principal angle, see \cref{lem:transverse-basis}, we have
\begin{equation}
	\label{eq:upperbound2}
	\|WG^{-1/2}\|_2
	=\|\Phi G^{-1/2}+EG^{-1/2}\|_2
	\leq 1 + \tan(\theta)
	\leq 2.
\end{equation}
This basic inequality will be used frequently without direct reference. For convenience, we define the matrix 
\begin{equation*}
	N
	:=\Phi^\dagger \calH(\eta)\overline W
	= G^{-1/2} U^* \calH(\eta)\overline W.
\end{equation*}
The following lemma provides an explicit formula for $E$.

\begin{lemma}\label{lem:Eerror3}
	We have the explicit formula
	\begin{align}
		E(A\overline G+N)
		&=P_\perp \calH(\eta)\overline W.
		\label{eq:E-intertwine} 
	\end{align}
\end{lemma}
\begin{proof}
	Using formulas \eqref{eq:Wformula} and \eqref{eq:takagi2}, a calculation shows that 
	\begin{align*}
		\tilde H \overline W
		&= \tilde H \overline{\tilde U} \, \overline{(U^* \tilde U)^{-1}} \, \overline{G^{1/2}} \\
		&= \tilde U \tilde \Sigma \, \overline{(U^* \tilde U)^{-1}} \, \overline{G^{1/2}} \\
		&= W G^{-1/2} (U^*\tilde U) \, \tilde \Sigma \, \overline{(U^* \tilde U)^{-1}} \, \overline{G^{1/2}}.
	\end{align*}
	We do another calculation to see that
	\begin{align*}
		U^* \tilde H \overline W 
		&= U^* \tilde H \overline{\tilde U} \, \overline{(U^* \tilde U)^{-1}} \, \overline{G^{1/2}} \\
		&= (U^* \tilde U) \, \tilde \Sigma \, \overline{(U^* \tilde U)^{-1}} \, \overline{G^{1/2}}.
	\end{align*}
	Combining the previous two formulas yields the identity
	\begin{equation}
		\tilde H \overline W 
		= W G^{-1/2} U^* \tilde H \overline W \label{eq:hankelhelp0}
	\end{equation}
	Note that
	$
	P_\perp \tilde H 
	= P_\perp \calH(y) + P_\perp \calH(\eta)
	= P_\perp \calH(\eta)
	$
	since $\calH(y)$ has rank $s$ and its range is $U$. On the other hand, $W=\Phi+E$ and $P_\perp W = E$ because $W$ is the tangent basis. Applying $P_\perp$ to \eqref{eq:hankelhelp0} and simplifying yields
	\begin{equation}
		P_\perp \calH(\eta) \overline W 
		= EG^{-1/2} U^* \tilde H \overline W \label{eq:hankelhelp2}
	\end{equation}
	To further simplify the right hand side, we note that $E$ is orthogonal to $U$, hence $\calH(y) \overline E =0$. Also note the matrix factorization $\calH(y)=\Phi \diag(a) \Phi^\top$ and that $U=\Phi G^{-1/2}$. Then 
	\begin{align*}
		U^* \tilde H \overline W
		&= U^* \calH(y) \overline W + U^* \calH(\eta) \overline W \\
		&=U^* \calH(y)\overline \Phi + U^* \calH(\eta) \overline W \\ 
		&=G^{1/2} A \overline{G} + G^{-1/2} \Phi^* \calH(\eta) \overline W.
	\end{align*}
	Inserting this into \eqref{eq:hankelhelp2}, we arrive at formula \eqref{eq:E-intertwine}. 
\end{proof}

The following lemma shows that $A \overline G+N$ is invertible when \eqref{eq:operator-small} holds and thus gives us a formula for $E$. From now on, we define
$$
M:=(A \overline G+N)^{-1}
$$

\begin{lemma}
	\label{lem:Enormestimate}
	Suppose that condition \eqref{eq:operator-small} holds. Then $A \overline G+N$ is invertible and
	\begin{equation}
		E
		= P_\perp \calH(\eta) \overline{W} M. \label{eq:Eexplicit}
	\end{equation}
	Additionally, we have the inequality,
	$$
	\|E\|_2
	\leq \frac{ 4 \|\calH(\eta)\|_2 }{a_{\min} \sigma_s(\Phi)}. 
	$$
\end{lemma}

\begin{proof}
	Formula \eqref{eq:Eexplicit} follows from \eqref{eq:E-intertwine} once we prove that 
	$A \overline G + N$ is invertible. To do this, we first factorize,
	\[
	A\overline G+N=(A+N\overline G^{-1})\overline G.
	\]
	Since $\|WG^{-1/2}\|_2\leq 2$, we get
	\[
	N\overline G^{-1}
	=G^{-1/2}U^*\calH(\eta)\overline W \overline G^{-1/2}\,\overline G^{-1/2},\qquad
	\|N\overline G^{-1}\|_2
	\leq\frac{2\|\calH(\eta)\|_2}{\sigma_s(\Phi)^2}.
	\]
	Condition \eqref{eq:operator-small} makes
	$\|A^{-1}N\overline G^{-1}\|_2\leq1/8$.
	By the Neumann-series estimate, we obtain
	\begin{equation}\label{eq:right-inverse}
		\|(A+N\overline G^{-1})^{-1}\|_2
		\leq\|(I+A^{-1}N\overline G^{-1})^{-1}\|_2\|A^{-1}\|_2
		\leq\frac2{a_{\min}}.
	\end{equation}
	Thus $M$ is well defined and also establishes the formula
	\begin{equation}\label{eq:right-factor}
		M=\overline G^{-1}(A+N\overline G^{-1})^{-1}.
	\end{equation}
	This completes the proof of \eqref{eq:Eexplicit}.
	
	It remains to prove the claimed estimate for $\|E\|_2$. Using formulas \eqref{eq:right-inverse} and \eqref{eq:right-factor}, we have
	\begin{align*}
		\|\overline WM\|_2
		&\leq \|WG^{-1/2}\|_2 \|G^{-1/2}\|_2\|(A+N\overline G^{-1})^{-1}\|_2
		\leq \frac4{a_{\min}\sigma_s(\Phi)}.
	\end{align*}
	Using this estimate in formula \eqref{eq:Eexplicit} completes the proof.
\end{proof}

\section{Fine properties of the tangent basis and Sylvester operator}
\label{sec:formulasappendix}

\subsection{Various formulas and identities}
\label{sec:formulas}

The next identities explain why the $\calT(E)$ can be much
smaller than $E$. There are two telescoping steps. The first moves a
shift through the Hankel matrix; the second moves a shift through the
Fourier projection. The only terms that do not cancel are endpoints
and a multiple of $\calT(E)$ itself. 

For $X\in\C^{(m+1)\times s}$, define a boundary operator,
\begin{equation}\label{eq:boundary-operator}
	\calB(X)
	=\Phi^*e_me_m^*X\Lambda
	-\Lambda\Phi^*e_0e_0^*X. 
\end{equation}
Recall the vectors $\eta_+$ and $\eta_-$ from \eqref{eq:etaplusminus}. We define an associated boundary operator,
\begin{equation}
	\calD_\eta(X)=\eta_+e_m^* X
	-\eta_-e_0^* X\Lambda,\qquad
\end{equation}

\begin{lemma}
	\label{lem:hankelshift}
	For any matrix $X\in \C^{(m+1)\times s}$, 
	\begin{equation}
		\calT \big(\calH(\eta) X\big)
		= \calD_\eta(X)	- \big( S_0 \calH(\eta) S_1^* \big) \,  \overline{\calT(\overline X)}\, \Lambda. \label{eq:hankelshift0}
	\end{equation}
\end{lemma}

\begin{proof}
	We will examine the rows of $S_0\calH(\eta)$ and $S_1\calH(\eta)$. Fix $0\leq j\leq m-1$. Notice that $e_j^* S_0 \calH(\eta)$ is the $j$-th row of $\calH(\eta)$, hence the row vector $[\eta_j,\dots,\eta_{j+m}]$. 
	On the other hand, $e_j^* S_1 \calH(\eta)$ is the $j+1$-th row of $\calH(\eta)$ 
	Thus,
	\begin{align*}
		e_j^* \calT\big( \calH(\eta) X \big) 
		&= e_j^* S_1 \calH(\eta) X  
		- e_j^* S_0 \calH(\eta) X  \Lambda \\
		&= \sum_{k=0}^{m} \eta_{j+k+1} \, \big( e_k^* X  \big) - \sum_{k=0}^{m} \eta_{j+k} \, \big( e_k^* X  \Lambda \big) \\
		&= \eta_{j+m+1} (e_m^* X )- \eta_j ( e_0^* X ) \Lambda  + \sum_{k=1}^{m} \eta_{j+k} \, \big( e_{k-1}^* X  - e_k^* X  \Lambda \big).
	\end{align*}
	For each $k=1,\dots,m$, we have  
	\begin{align*}
		e_{k-1}^* X  - e_k^* X  \Lambda
		&=e_{k-1}^* S_0 X - e_{k-1}^* S_1 X \Lambda 
		=-e_{k-1}^* \overline{\calT(\overline X)} \Lambda.
	\end{align*}
	Combining the above yields, for each $0\leq j\leq m-1$,
	\begin{equation*}
		e_j^* \calT\big( \calH(\eta) X \big)
		=\eta_{j+m+1} (e_m^* X )- \eta_j ( e_0^* X ) \Lambda - \sum_{k=1}^{m} \eta_{j+k} \, e_{k-1}^* \overline{\calT(\overline X)} \Lambda.
	\end{equation*}
	Thus we have derived the formula \eqref{eq:hankelshift0}.
\end{proof}

Equation \ref{eq:hankelshift0} has a pretty remarkable property when specialized to $X=\overline W$. The image of $\calH(\eta) \overline W$ under $\calT$ is necessarily a sum of two rank one terms, and a second quantity that has norm at most $\|\calH(\eta)\|_2 \|\calT(E)\|_2$ because $\calT(E)=\calT(W)$ in the tangent basis. This lemma tells us that $\calT(\calH(\eta)\overline W)$ is significantly smaller than what one would naively expect.

We now need to calculate $T(E)$. A naive approach is to use the product rule: for $X\in \C^{(m+1)\times s}$ and $Y\in \C^{s\times s}$ 
\begin{equation}
	\calT(XY)
	=\calT(X)Y + S_0 X [\Lambda, Y]. \label{eq:Tproduct}
\end{equation}
The issue is that the second term may be large unless the commutator term is small. This of course happens if $Y$ is diagonal. 

It turns out that commutator terms $[\Lambda,G]$ and 
$[\Lambda,\overline G]$ are smaller than expected. Letting $\lambda_j:=e^{2\pi i \omega_j}$ and that the entries of $G$ can be directly computed using $G:=\Phi^*\Phi$. Since $G_{jk}=\sum_{q=0}^{m}\overline\lambda_j^{\,q}\lambda_k^q$, a geometric-series telescoping argument gives
\begin{align*}
	[\Lambda,G]_{jk}
	&=(\lambda_j-\lambda_k)
	\sum_{q=0}^{m}\overline\lambda_j^{\,q}\lambda_k^q
	=\lambda_j-\overline\lambda_j^{\,m}\lambda_k^{m+1},\\
	[\Lambda,\overline G]_{jk}
	&=\lambda_j^{m+1}\overline\lambda_k^{\,m}-\lambda_k.
\end{align*}
Thus the exact rank-two factorizations are
\begin{equation}
	\begin{split}
		[\Lambda,G]
		&=\Lambda \Phi^*e_0 e_0^*\Phi -\Phi^*e_me_m^*\Phi\Lambda,\\
		[\Lambda,\overline G]&=\Lambda\Phi^\top e_me_m^*\overline\Phi- \Phi^*e_0  e_1^* \overline\Phi.
	\end{split} \label{eq:gram-factors}
\end{equation}
The generic norm bound $\|[\Lambda,G]\|_2\leq 2s$ follows immediately, but it is too wasteful since the low rank terms in \eqref{eq:gram-factors} have favorable interactions when multiplied by other Fourier type matrices. 

%
%
%
%
%

For convenience, we set
\[
L=I_m-S_0WG^{-1}(S_0\Phi)^*.
\]
The matrix $L$ is essentially negligible because we will eventually show that $\|L\|_2\leq3$. We are finally ready to establish a desired formula for $\calT(E)$. 

\begin{lemma} \label{lem:TEformula}
	If condition \eqref{eq:operator-small} holds, then
	\begin{equation*}
		\begin{split}
			\calT(E)=&-L S_0\calH(\eta)S_1^*\overline{\calT(E)}\Lambda M + L\calD_\eta(\overline W)M \\
			&+S_0WG^{-1}\calB(\calH(\eta)\overline W)M
			+S_0WG^{-1}[\Lambda,G]NM
			-S_0EA[\Lambda,\overline G]M.
		\end{split}
	\end{equation*}
\end{lemma}

\begin{proof}
	Rewrite \eqref{eq:E-intertwine} as
	\[
	E(A\overline G+N)=\calH(\eta)\overline W-P\calH(\eta)\overline W
	=\calH(\eta)\overline W- \Phi N.
	\]
	Apply $\calT$ to both sides; By the product rule \eqref{eq:Tproduct}, 
	$\calT(\Phi)=0$, and $[\Lambda,A]=0$, we see that
	\begin{align*}
		\calT(E)(A\overline G+N) + S_0E\big(A[\Lambda,\overline G]+[\Lambda,N]\big)
		&=\calT(\calH(\eta)\overline W) - S_0\Phi[\Lambda,N].
	\end{align*}
	Rearranging, we get
	\begin{align*}
		\calT(E)(A\overline G+N)
		=\calT(\calH(\eta)\overline W)-S_0W[\Lambda,N]
		-S_0EA[\Lambda,\overline G].
	\end{align*}
	Multiplication by $M:=(A\overline G+N)^{-1}$ gives
	\begin{equation}\label{eq:residual-before-elimination}
		\calT(E)=\calT(\calH(\eta)\overline W)M-S_0W[\Lambda,N]M-S_0EA[\Lambda,\overline G]M.
	\end{equation}
	
	Finally, we need to deal with $[\Lambda,N]$. Note that 
	\begin{equation}
		G[\Lambda,\Phi^\dagger X]
		=(S_0\Phi)^*\calT(X)-\calB(X)-[\Lambda,G]\Phi^\dagger X,
		\label{eq:comm-general}
	\end{equation}
	because a calculation shows 
	\[
	[\Lambda,G\Phi^\dagger X]
	=[\Lambda,G]\Phi^\dagger X+G[\Lambda,\Phi^\dagger X].
	\]
	Applying \eqref{eq:comm-general} with $X=\calH(\eta)\overline W$ and using the definition of $N:=\Phi^\dagger \calH(\eta)\overline W$,
	\[
	[\Lambda,N]
	=G^{-1}\Big( (S_0\Phi)^*\calT(\calH(\eta)\overline W)
	-\calB \big(\calH(\eta)\overline W\big)-[\Lambda,G]N\Big).
	\]
	Substituting this into \eqref{eq:residual-before-elimination}, using identity \eqref{eq:hankelshift0} for $X=\overline W$, and simplifying everything completes the proof.	
\end{proof}

With these formulas at hand, the structure for upper bounding $\|\calT(E)\|_2$ optimally is more clear. The first term in the formula in Lemma~\ref{lem:TEformula} has norm at most $c\|\calT(E)\|_2$ for a $c<1$ under noise condition \eqref{eq:operator-small}, hence can be safely absorbed back into the left hand side which has norm $\|\calT(E)\|_2$. The remaining terms are low rank terms which are much smaller than expected to various properties of Fourier and Hankel matrices. The analytic components are carried out in \cref{sec:analytic}.

\subsection{Row estimates for Fourier subspaces}
\label{sec:analytic}

There is a fundamental connection between $\Phi$ and exponential sums. For a $b\in \C^s$, consider $f_b(t)=\sum_{j=1}^s b_j e^{2\pi i t\omega_j}$ parameterized by its coefficients $b$. Since $\Phi b$ is the evaluation of $f$ on $\{0,1,\dots,m\}$, 
\begin{equation}\label{eq:exponentialsum}
	\sum_{k=0}^m |f_b(k)|^2 = \|\Phi b\|_2^2=\|G^{1/2}b\|_2^2. 
\end{equation}
By using this relationship between exponential sums and $\Phi$, we can derive the next inequalities.

\begin{lemma}
	\label{lem:endpoints}
	For any integers $m\geq s$, it holds that $\alpha \sqrt{m+1} \geq 1$,  
	\begin{align*}
		&\max\big\{\|e_0^*\Phi\Lambda^*G^{-1/2}\|_2,
        \|e_m^*\Phi\Lambda G^{-1/2}\|_2\big\}\leq\frac{\alpha}{\sqrt{1-\alpha^2}}, \\
        &\|\overline G^{1/2}\Lambda\overline G^{-1/2}\|_2
		\leq\frac{1}{\sqrt{1-\alpha^2}}, \qquad 
		\|e_m^*\overline\Phi M\|_2
		\leq\frac{2\alpha}{a_{\min}\sigma_s(\Phi)}, \\
		&\|e_1^*\Phi M\|_2
		\leq\frac{2\alpha}{a_{\min}\sqrt{1-\alpha^2}\sigma_s(\Phi)}.
	\end{align*}
\end{lemma}
\begin{proof}
	For the first one, we have
	$$
	1=|e_0^* \Phi e_1|
	=|e_0^* U U^*\Phi e_1|
	\leq \|e_0^* U\|_2 \|\Phi e_j\|_2
	=\alpha \sqrt{m+1}. 
	$$
	
	For the second one, note $f_{\Lambda^* b}(t)=\sum_{j=1}^s b_j e^{-2\pi i\omega_j} e^{2\pi i t \omega_j}$ has the same integer samples as $f_b$ except shifted by one. Then \eqref{eq:exponentialsum} and the first inequality of this lemma applied to $f_{\Lambda^*b}$ imply that
	\[
	|f_b(-1)|^2
	= |e_0^*\Phi \Lambda^* b|^2
	\leq \|e_0^*U\|_2^2 \| \Phi \Lambda^* b\|_2^2
	= \alpha^2
	\left(|f_b(-1)|^2+\sum_{k=0}^{m-1}|f_b(k)|^2\right).
	\]
	Rearranging gives
	$|f_b(-1)|^2\leq\frac{\alpha^2}{1-\alpha^2}\sum_{k=0}^{m}|f_b(k)|^2$ for each $b$. Taking the sup over $b$ proves the statement for $k=-1$. The proof for $k=m+1$ is analogous.
	
	For the third one, we see that
	$$
	\|\overline G^{1/2}\Lambda\overline G^{-1/2}\|_2^2
	=\| G^{1/2}\Lambda^* G^{-1/2}\|_2^2
	= \sup_{b\ne 0} \frac{\| G^{1/2}\Lambda^* b\|_2^2}{\|G^{1/2} b\|_2^2}
	= \sup_{b\ne 0} \frac{\sum_{k=0}^m |f_{\Lambda^* b}(k)|^2}{\sum_{k=0}^m |f_{b}(k)|^2}.
	$$
	Since $f_{\Lambda^* b}(k)=f_b(k-1)$, applying the seond inequality of this lemma, we have
	$$
	\|\overline G^{1/2}\Lambda\overline G^{-1/2}\|_2^2
	= \sup_{b\ne 0} \left( 1+ \frac{|f_b(-1)|^2-|f_b(m)|^2}{\sum_{k=0}^m |f_{b}(k)|^2} \right)
	\leq 1+\frac{\alpha^2}{1-\alpha^2}
	=\frac 1{1-\alpha^2}.
	$$ 
	
	For the fourth one, we use the formula for $M$ in \eqref{eq:right-factor} to write
	$$
	e^*_m \overline \Phi M
	=e^*_m \overline \Phi \, \overline G^{-1/2} \overline G^{-1/2} (A+N\overline G^{-1})^{-1},
	$$
	which is then controlled by the first inequality of this lemma and \eqref{eq:right-inverse}.
	
	For the fifth one, we observe that $e_1^* \Phi = e_0^* \overline \Phi \Lambda$ and use formula for $M$ in \eqref{eq:right-factor} to deduce
	$$
	e_1^* \Phi M
	= e_0^* \Phi \overline G^{-1/2} (\overline G^{1/2} \Lambda \, \overline G^{-1/2}) \overline G^{-1/2} (A+N\overline G^{-1})^{-1}.
	$$
	This term is controlled by the fourth inequality of this lemma and \eqref{eq:right-inverse}.
\end{proof}


Let us record a few additional inequalities that will be useful later.

\begin{lemma}
	\label{lem:normestimates}
	Under assumption \eqref{eq:operator-small}, we have
	\begin{align*}
		\|M\|_2
		&\leq \frac2{a_{\min}\sigma_s(\Phi)^2}, \qquad
		\|\overline WM\|_2
		\leq \frac4{a_{\min}\sigma_s(\Phi)}, \\ 
		\|\overline W\Lambda M\|_2
		&\leq\frac4{a_{\min}\sqrt{1-\alpha^2}\sigma_s(\Phi)}, \qquad
		\|E\|_2\leq \frac{4\|\calH(\eta)\|_2}{a_{\min} \sigma_s(\Phi)} .
	\end{align*}
\end{lemma}

\begin{proof}
	Using \eqref{eq:right-inverse} and \eqref{eq:right-factor}, we see that
	\begin{align*}
		\|M\|_2
		\leq \|G^{-1}\|_2 \|(A+N\overline G^{-1})^{-1}\|_2
		\leq \frac2{a_{\min}\sigma_s(\Phi)^2}.
	\end{align*}
	The second inequality was already proved in the proof of \cref{lem:Enormestimate}. For the third one, using formula \eqref{eq:right-factor}, we express
	\[
	\overline W\Lambda M
	=\overline {W} \overline G^{-1/2} (\overline G^{1/2}\Lambda\overline G^{-1/2})
	\overline G^{-1/2}(A+N\overline G^{-1})^{-1}.
	\]
	Then using \eqref{eq:right-inverse} and \cref{lem:endpoints} completes the proof of this part. For the last one, we use \eqref{eq:Eexplicit} to see that
	$
	\|E\|_2
	\leq \|\calH(\eta)\|_2 \|\overline W M\|_2
	$
	and apply the second inequality of this lemma. 
\end{proof}

From here, we obtain some improved estimates if we only examine the first or last row. We remark importantly that the following results require the assumption \eqref{eq:sr-noise-2} which is stronger than \eqref{eq:operator-small}. 

\begin{lemma}\label{lem:rowbounds}
	Under the noise condition \eqref{eq:sr-noise-2}, we have
	\begin{align*}
		\max_{k\in\{0,m\}}\|e_k^*\overline WM\|_2
		&\leq\frac{4\alpha}{a_{\min}\sigma_s(\Phi)},\\
		\max_{k\in\{0,m\}}\|e_k^*\overline W\Lambda M\|_2
		&\leq\frac{4\alpha}{a_{\min}\sqrt{1-\alpha^2}\sigma_s(\Phi)}.
	\end{align*}
\end{lemma}

\begin{proof}
	We use \eqref{eq:right-factor} to get
	\begin{align*}
		e_k^*\overline W M 
		&= e_k^*\overline W \overline G^{-1/2} \overline G^{-1/2} (A+N\overline G^{-1})^{-1}, \\
		e_k^*\overline W\Lambda M
		&=e_k^*\overline W \overline G^{-1/2} (\overline G^{1/2} \Lambda \overline G^{-1/2}) \overline G^{-1/2} (A+N\overline G^{-1})^{-1}.
	\end{align*}
 	Using \eqref{eq:right-inverse} and \cref{lem:endpoints}, we see that the proof is complete once we can prove that 
 	\begin{equation*}
 		\max_{k\in\{0,m\}}\|e_k^* WG^{-1/2}\|_2\leq2\alpha.
 	\end{equation*}
	For $k\in \{0,m\}$, we use the formula \eqref{eq:Eexplicit} for $E$ and $P_\perp=I-UU^*$ to get
	\begin{align*}
		\max_{k\in\{0,m\}} \|e_k^*E\|_2
		&\leq \max_{k\in\{0,m\}} \big(\|e_k^*\calH(\eta)\|_2
		+\|e_k^*U\|_2\|\calH(\eta)\|_2\big)\|\overline WM\|_2.
	\end{align*}
	Using \cref{lem:endpoints,lem:normestimates} to control these terms, we obtain
	$$
	\max_{k\in\{0,m\}} \|e_k^*E\|_2 \leq\frac{4(\|\eta\|_2+\alpha\|\calH(\eta)\|_2)}
	{a_{\min}\sigma_s(\Phi)}.
	$$
	Condition \eqref{eq:sr-noise-2} implies \eqref{eq:operator-small} and also 
	\[
	\|E G^{-1/2}\|_2
	\leq \frac{2\|\calH(\eta)\|_2}{a_{\min}\sigma_s(\Phi)^2}
	\leq \frac 1 8 \sigma_s(S_0 U) 
	=\frac{1}{8} \sqrt{1-\alpha^2}.
	\]
	From $WG^{-1/2}=U+EG^{-1/2}$, the previous upper bound for $\|e_k^* E\|_2$, and that $\alpha\sqrt{m+1}\geq1$ from \cref{lem:endpoints}, we have 
	\begin{align*}
		\max_{k\in\{0,m\}}\|e_k^* WG^{-1/2}\|_2
		&\leq \max_{k\in\{0,m\}} \left( \|e_k^*U\|_2 + \|e_k EG^{-1/2}\|_2 \right) \\
		&\leq\alpha+\frac{4(\|\eta\|_2+\alpha\|\calH(\eta)\|_2)}
		{a_{\min}\sigma_s(\Phi)^2}\\
		&\leq\alpha+\frac{8\alpha\sqrt{m+1}\|\eta\|_2}
		{a_{\min}\sigma_s(\Phi)^2}.
	\end{align*}
	Under the noise
	hypothesis, the last expression is at most
	$\alpha+\alpha\sqrt{1-\alpha^2}/2\leq3\alpha/2$. This completes the proof of the lemma.
\end{proof}

Finally, the formula for $\calT(E)$ also contains a $EA$ term, which is controlled by the following. 

\begin{lemma} \label{lem:amplitudes}
	If \eqref{eq:operator-small} holds, then 
	\begin{equation*} 
		\|EA\Phi^\top e_0\|_2\leq6\alpha\|\calH(\eta)\|_2,\qquad
		\|EA\Lambda\Phi^\top e_m\|_2\leq
		\frac{6\alpha}{\sqrt{1-\alpha^2}}\|\calH(\eta)\|_2.
	\end{equation*}
\end{lemma}

\begin{proof}
	Starting with formula
	\eqref{eq:E-intertwine}, subtracting $EN$, and using the definition of $N$, we obtain
	\begin{align*}
		EA\overline G
		= P_\perp \calH(\eta) \overline W - EN 
		=(P_\perp-E\Phi^\dagger)\calH(\eta)\overline W
		=(I-W\Phi^\dagger)\calH(\eta)\overline W.
	\end{align*}
	It follows that
	\begin{equation}\label{eq:ED}
		EA=(I-W\Phi^\dagger)\calH(\eta)\overline W\,\overline G^{-1}.
	\end{equation}
	Because $W\Phi^\dagger= W G^{-1/2}U^*$, we see that $\|I-W\Phi^\dagger\|_2 \leq 1 +\|W G^{-1/2}\|_2\leq 3$. Hence, we have
	$$
	\| EA\Phi^\top e_0\|_2
	\leq \|(I-W\Phi^\dagger)\|_2 \|\calH(\eta)\|_2 \|\overline W\,\overline G^{-1/2}\|_2 \| G^{-1/2} \Phi^* e_0\|_2,
	$$
	whose terms can be controlled by \cref{lem:endpoints}. For the second inequality, 
	$$
	\|EA\Lambda\Phi^\top e_m\|_2
	\leq \|(I-W\Phi^\dagger)\|_2 \|\calH(\eta)\|_2 \|\overline W\,\overline G^{-1/2}\|_2 \| e_m^* \Phi \Lambda G^{-1/2} \|_2,
	$$
	whose terms can be controlled by \cref{lem:endpoints}.
\end{proof}

\subsection{Proof of \cref{lem:espritright}}
\label{proof:residual}

\begin{proof}
	We first show that \eqref{eq:sr-noise-2} implies \eqref{eq:operator-small}, which indeed holds because
	$$
	\|\calH(\eta)\|_2
	\leq \sqrt{m+1} \, \|\eta\|_2
	\leq \frac 1{16} a_{\min} \sigma_s(\Phi)^2 \sigma_s(S_0U)
	\leq \frac 1{16} a_{\min} \sigma_s(\Phi)^2. 
	$$
	The assumptions of \cref{lem:TEformula} hold (same for the other lemmas in this section), and we proceed to estimate the five terms in the formula for $\calT(E)$ given by that lemma. Note $S_0$, $S_1$, and $\Lambda$ have norm one, and $\|L\|_2\leq 3$ because $\|S_0WG^{-1}\Phi^* S_0^*\|_2 \leq \|WG^{-1/2}\|_2\leq 2$.
	\begin{enumerate}
		\item 
		We use \cref{lem:normestimates} to see that 
		\[
		\big\| L S_0\calH(\eta)S_1^*\overline{\calT(E)}\Lambda M \big\|_2 
		\leq 3\|\calH(\eta)\|_2 \|\calT(E)\|_2 \|M\|_2
		\leq 
		\frac{6\|\calH(\eta)\|_2}{a_{\min}\sigma_s(\Phi)^2}\|\calT(E)\|_2.
		\]
		\item 
		We use that $\|\eta_\pm\|_2\leq\|\eta\|_2$ and \cref{lem:rowbounds} to get
		\begin{align}
			\|L\calD_\eta(\overline W)M\|_2
			&\leq 3\|\eta\|_2 \, \big(\|e_m^*\overline WM\|_2
			+\|e_0^*\overline W\Lambda M\|_2\big)
			\leq\frac{24\alpha\|\eta\|_2}{a_{\min}\sqrt{1-\alpha^2}\sigma_s(\Phi)}.
			\label{eq:forcing-direct}
		\end{align}
		\item 
		We expand $\calB(\calH(\eta)\overline W)$ first and then take the norm to get
		\begin{align*}
			&\|S_0WG^{-1}\calB(\calH(\eta)\overline W)M\|_2 \\
			&=\|S_0 WG^{-1}\Phi^*e_m e_m^*\calH(\eta)\overline W\Lambda M
			-S_0 WG^{-1}\Lambda\Phi^*e_0e_0^*\calH(\eta)\overline WM\|_2\\
			&\leq \|WG^{-1/2}\|_2 \|G^{-1/2} \Phi^*e_m\|_2 \|\eta\|_2 \|\overline W\Lambda M\|_2 \\
			&\qquad + \|WG^{-1/2}\|_2 \|G^{-1/2}\Lambda\Phi^*e_0\|_2 \|\eta\|_2 \|\overline WM\|_2.
		\end{align*}
		Each of these terms can be  bounded individually by \cref{lem:endpoints,lem:normestimates}. This yields the upper bound
		\begin{equation}\label{eq:forcing-boundary}
			\|S_0WG^{-1}\calB(\calH(\eta)\overline W)M\|_2
			\leq\frac{16\alpha\|\eta\|_2}{a_{\min}\sqrt{1-\alpha^2}\sigma_s(\Phi)}.
		\end{equation}
		\item 
		We use that $[\Lambda,G]$ is a rank two term due to \eqref{eq:gram-factors}. Then
		\begin{align*}
			S_0WG^{-1}[\Lambda,G]NM
			&=S_0 WG^{-1} \Lambda \Phi^*e_0 e_0^*\Phi NM - S_0 WG^{-1}  \Phi^*e_me_m^*\Phi\Lambda NM.
		\end{align*}
		For the first term, we note that 
		$N=\Phi^\dagger \calH(\eta)\overline W$ and $\|e_0^*\Phi\Phi^\dagger\|_2=\|e_0^*U\|_2=\alpha$. Then we apply \cref{lem:endpoints,lem:normestimates} to get
		\begin{align*}
			&\|S_0 WG^{-1}\Lambda\Phi^*e_0 e_0^*\Phi NM\|_2 \\
			&\qquad\leq\|WG^{-1/2}\|_2 \|G^{-1/2}\Lambda\Phi^*e_0\|_2\|e_0^* U\|_2
			\|\calH(\eta)\|_2\|\overline WM\|_2\\
			&\qquad\leq\frac{8\alpha^2\|\calH(\eta)\|_2}
			{a_{\min}\sqrt{1-\alpha^2}\sigma_s(\Phi)}.
		\end{align*}
		For the other rank-one term, a similar argument gives
		\begin{align*}
			&\|S_0 WG^{-1}  \Phi^*e_me_m^*\Phi\Lambda NM\|_2  \\
			&\qquad \leq \|WG^{-1/2}\|_2 \|U^* e_m\|_2 \|e_m^*\Phi \Lambda G^{-1/2}\|_2 \|\calH(\eta)\|_2 \| \overline W M\|_2 \\
			&\qquad \leq \frac{8 \alpha^2 \|\calH(\eta)\|_2}{a_{\min} \sqrt{1-\alpha^2} \sigma_s(\Phi)}.
		\end{align*}
		Therefore
		\begin{equation}\label{eq:forcing-noise-comm}
			\|S_0WG^{-1}[\Lambda,G]NM\|_2
			\leq\frac{16\alpha^2\|\calH(\eta)\|_2}
			{a_{\min}\sqrt{1-\alpha^2}\sigma_s(\Phi)}.
		\end{equation}
		\item 
		We expand $[\Lambda,\overline G]$ using formula \eqref{eq:gram-factors}. We have
		\[
		EA[\Lambda,\overline G]M
		= EA\Lambda\Phi^\top e_m e_m^*\overline\Phi M- EA\Phi^\top e_0e_1^*\Phi M.
		\]
		Using \cref{lem:endpoints,lem:amplitudes}, the first term has norm at most
		\[
		\|EA\Lambda\Phi^\top e_m e_m^*\overline\Phi M\|_2
		\leq \|EA\Lambda\Phi^\top e_m \|_2 \|e_m^*\overline\Phi M\|_2
		\leq \frac{12\alpha^2\|\calH(\eta)\|_2}{a_{\min} \sqrt{1-\alpha^2} \sigma_s(\Phi)}.
		\]
		The second term has the same upper bound. Therefore
		\begin{equation}\label{eq:forcing-signal-comm}
			\|EA[\Lambda,\overline G]M\|_2
			\leq\frac{24\alpha^2\|\calH(\eta)\|_2}
			{a_{\min}\sqrt{1-\alpha^2}\sigma_s(\Phi)}.
		\end{equation}
	\end{enumerate}
	Combining the five estimates gives
	\begin{align}
		\|\calT(E)\|_2
		&\leq 
		\frac{40\alpha}{a_{\min}\sqrt{1-\alpha^2}\sigma_s(\Phi)}
		(\|\eta\|_2+\alpha\|\calH(\eta)\|_2)+\frac{6\|\calH(\eta)\|_2}{a_{\min}\sigma_s(\Phi)^2}\|\calT(E)\|_2.
		\label{eq:residual-absorb}
	\end{align}
	The deterministic noise condition bounds the last coefficient by
	\[
	\frac{6\|\calH(\eta)\|_2}{a_{\min}\sigma_s(\Phi)^2}
	\leq\frac{6\sqrt{1-\alpha^2}}{16}\leq\frac38<\frac12.
	\]
	Using this bound in the rightmost term of  \eqref{eq:residual-absorb} and moving it to the left completes the proof of the lemma.
\end{proof}

\section{Improved nonharmonic uncertainty principle}
\label{sec:nonharmonic}
The following is a variational property of $\sigma_s(S_0 U)$ which was discovered in our prior work \cite{li2020super}, but here we give a simpler proof. 

\begin{lemma}
	\label{lem:nonharmoinccombined}
	Let $m\geq s$ and $U=\range(\Phi_{m+1}(\Omega))$ for some $\Omega\subset \T$ of cardinality $s$. Suppose $p$ is a monic and analytic trigonometric polynomial of degree $m$ such that $p=0$ on $\Omega$. Then
	\begin{equation*}
		\sigma_s^2(S_0 U)
		\geq  \|p\|_{L^2(\T)}^{-2}. 
	\end{equation*} 
\end{lemma}

\begin{proof}
	Let $u\in \C^{m+1}$ be the vector of coefficients of $p$. Since $\Phi^\top u$ is the evaluation of $p$ on $\Omega$ and
	$p$ vanishes on $\Omega$, we have $\Phi^* \overline{u}=0$. We also have $e_m^* u=1$ by assumption. By Cauchy--Schwarz and Plancherel's theorem,
	\[
	1=|e_m^*(I-UU^*) \overline u|
	\le \|(I-UU^*)e_m\|_2\,\|p\|_{L^2(\T)}.
	\]
	By property \eqref{eq:rowsofU}, we see that
	$$
	\|(I-UU^*)e_m\|_2^2
	=1-\|e_m^*U\|_2^2=1-\alpha^2=\sigma_s^2(S_0U).
	$$
	This completes the proof.
\end{proof}

This lemma relates $\sigma_s(S_0U)$ to polynomials that vanish on $\Omega$. To get the best possible lower bound for the former, we want the polynomial to have small $L^2$ norm on the circle. We will construct $p$. To further simplify the problem, we recall the following {\it sparsity decomposition} result.

\begin{proposition}[Proposition 7.1 in \cite{li2025multiscale}]
	\label[proposition]{prop:sparsitydecomp}
	For any $\tau \in (0,1/2]$ and non-empty finite set $\Omega\subset\T$, letting $\nu:=\nu(\tau,\Omega)$ be the $\tau$-local sparsity of $\Omega$, there exist non-empty disjoint subsets $\Gamma_1,\dots,\Gamma_\nu$ whose union is $\Omega$ and $\Delta(\Gamma_j)>\tau$ for each $j$.  
\end{proposition}

At the present moment it is not obvious why such a decomposition will be helpful, but this will be made clear in the subsequent results. 

From here, we aim to construct an appropriate polynomial $p_j$ such that $p_j=0$ on the set $\Gamma_j$ given by \cref{prop:sparsitydecomp}, and then multiply all the $p_j$'s together. The main obstruction here is not feasibility but efficiency -- we want each $p_j$ to have small norm as
\begin{equation}
	\label{eq:normprod}
	\|p_1 \cdots p_\nu \|_{L^\infty(\T)}^2
	\leq \prod_{j=1}^\nu \| p_j\|_{L^\infty(\T)}^2. 
\end{equation}
The appeal of \cref{prop:sparsitydecomp} is that we can directly apply \cref{thm:andrievskii}. Now we are ready to combine the above results in the setting where the density criterion holds.

\subsection{Proof of \cref{thm:improved-nonharmonic}}
\label{proof:improved-nonharmonic}
\begin{proof}
	In view of \cref{lem:nonharmoinccombined}, the proof is complete once we show there is a monic and analytic trigonometric polynomial $p$ of degree $m$ such that $p=0$ on $\Omega$, and 
	$$
	\|p\|_{L^\infty(\T)}^2 
	\leq \exp \left( 4C_\AB(\beta/2) s \nu/m \right). 
	$$	 
	Let $\nu:=\nu(\tau,\Omega)$ for convenience. Recalling the sparsity decomposition in \cref{prop:sparsitydecomp} and the $(m,\tau,\beta)$ density criterion, we have a disjoint union
	\begin{equation}
		\label{eq:sparsitydecomposition}
		\Omega = \Gamma_1 \cup \cdots \cup \Gamma_\nu \andspace
		\Delta(\Gamma_j)\geq \tau.
	\end{equation}
	Also by the definition of $(m,\tau,\beta)$ density criterion, we have
	\begin{equation}
		\label{eq:Omegajsep}
		\Delta(\Gamma_j)
		\geq \tau
		\geq \frac{\beta \nu} m
		\geq \frac{\beta/2}{\lfloor m/\nu \rfloor}.
	\end{equation}
	For the final inequality we used that $m/\nu \leq 2 \lfloor m/\nu \rfloor$ and that $\lfloor m/\nu \rfloor$ is nonzero because $\nu\leq s$ and $m\geq 2\beta s$. 
	
	For each $j \in \{1,\dots,\nu\}$, we apply \cref{thm:andrievskii} to $\Gamma_j$ with $\lfloor m/\nu \rfloor$ in place of $m$, which is justified by \eqref{eq:Omegajsep} and that $\beta>2$, to yield a monic and analytic trigonometric polynomial $p_j$ of degree $\lfloor m/\nu \rfloor$ that vanishes on $\Gamma_j$ and 
	$$
	\|p_j\|_{L^\infty(\T)}
	\leq 1 + C_\AB(\beta/2) \frac {|\Gamma_j|}{\lfloor m/\nu \rfloor}
	\leq 1 + 2C_\AB(\beta/2)  \frac {|\Gamma_j|\nu} m.
	$$
	Therefore, setting $p=p_1\cdots p_\nu$, we see that $p$ is a monic and analytic trigonometric polynomial that has degree $\nu \lfloor m/\nu \rfloor\leq m$. If $p$ does not have degree $m$, we can multiply it by $e^{2\pi i (m-\nu \lfloor m/\nu \rfloor)t}$ without changing its norm. It remains to control the sup-norm of $p$. Using the inequality $1+t\leq e^t$ for $t\geq 0$, that the decomposition of $\Omega$ in \eqref{eq:sparsitydecomposition} is a disjoint union, and $|\Omega|=s$, we have
	\begin{align*}
		\|p\|_{L^\infty(\T)}^2
		&\leq \prod_{j=1}^\nu \left( 1 + 2C_\AB(\beta/2) |\Gamma_j| \nu/ m \right)^2 \\
		&\leq \exp\left( 4C_\AB(\beta/2)  \frac \nu m \sum_{j=1}^\nu |\Gamma_j| \right)
		= \exp \left( 4C_\AB(\beta/2) s \nu / m \right). 
	\end{align*}
	This proves the theorem.
\end{proof}

\section*{Acknowledgments}

WL is partially supported by NSF Awards \#2309602 and \#2607872 and a PSC-CUNY Cycle 57 Grant. Both authors thank Dmitry Batenkov, Nuha Diab, and Wenjing Liao for helpful discussions that took place over the past several years. 

\section*{Statement on AI use}

The mathematical approach and strategy were developed by the authors without the use of AI. GPT-6 Astra was used in technical components, such as derivation of various formulas, help with inequalities, and running numerical experiments to check plausibility of arguments. AI was used for proof-reading and polishing of presentation. The authors assume responsibility for all content.

\bibliography{newESPRIT}
\bibliographystyle{plain}

\end{document}